\documentclass[11pt,reqno]{amsart}
\usepackage[T1]{fontenc}
\usepackage[utf8]{inputenc}
\usepackage{amsmath,amssymb,amsthm,mathtools}
\usepackage{geometry}
\usepackage{lmodern}
\usepackage{microtype}
\usepackage{graphicx}
\usepackage{tikz}
\usetikzlibrary{arrows.meta}
\usepackage{placeins,needspace}
\usepackage[hidelinks,bookmarksnumbered]{hyperref}
\hypersetup{pdftitle={Reflexive Banach space with Scalar-plus-compact property},
  pdfauthor={Penghui Wang and Zeyou Zhu}}

\definecolor{ink}{HTML}{19394A}
\definecolor{teal}{HTML}{175854}
\definecolor{wash}{HTML}{F1F6F5}
\definecolor{cool}{HTML}{F0F4F7}
\definecolor{border}{HTML}{819EA4}
\definecolor{arrow}{HTML}{466875}
\newcommand{\sx}[1]{\S\,\ref{s#1}}
\newcommand{\nm}[1]{\lVert#1\rVert}

\numberwithin{equation}{section}
\newtheorem{theorem}{Theorem}[section]
\newtheorem{proposition}[theorem]{Proposition}
\newtheorem{lemma}[theorem]{Lemma}
\newtheorem{corollary}[theorem]{Corollary}
\newtheorem{definition}[theorem]{Definition}
\theoremstyle{remark}
\newtheorem{remark}{Remark}[section]
\theoremstyle{definition}
\newtheorem{problem}[theorem]{Problem}

\newcommand{\F}{\mathbb{F}}
\newcommand{\R}{\mathbb{R}}
\newcommand{\C}{\mathbb{C}}
\newcommand{\N}{\mathbb{N}}
\newcommand{\Q}{\mathbb{Q}}
\newcommand{\vp}{\varphi}
\newcommand{\dist}{\operatorname{dist}}
\newcommand{\supp}{\operatorname{supp}}
\newcommand{\aco}{\operatorname{aco}}
\newcommand{\spann}{\operatorname{span}}

\newcommand{\frX}{\mathfrak{X}}
\newcommand{\frY}{\mathfrak{Y}}
\newcommand{\frE}{\mathfrak{E}}
\newcommand{\frF}{\mathfrak{F}}

\newcommand{\frS}{\mathfrak{S}}
\newcommand{\ops}{\mathcal{L}}
\newcommand{\cpt}{\mathcal{K}}
\newcommand{\coeffs}{\mathcal{C}}
\newcommand{\ratcoeffs}{\mathcal{A}}
\newcommand{\ratdual}{\mathcal{B}}
\newcommand{\tests}{\mathcal{F}}
\newcommand{\dualhull}{\mathcal{V}}
\newcommand{\profile}{\Psi}
\newcommand{\semid}{\rho}

\allowdisplaybreaks[1]
\newcommand{\cspan}[1]{\overline{\spann}\,\{#1\}}
\newcommand{\ahspace}{\frX_{\mathrm{AH}}}
\newcommand{\ispSpace}{\frX_{\mathrm{ISP}}}

\makeatletter
\renewcommand{\@settitle}{%
  \begin{center}\Large\bfseries\@title\par\end{center}}
\renewcommand{\paragraph}{\@startsection{paragraph}{4}%
  {\z@}{.8\baselineskip plus .2\baselineskip}{-1em}{\normalfont\bfseries}}
\makeatother

\title[Reflexive Banach space with scalar-plus-compact property]
{Reflexive Banach space with scalar-plus-compact property}

\author{Penghui Wang}
\address{Penghui Wang: School of Mathematics, Shandong University, Jinan, 250100, China}
\email{phwang@sdu.edu.cn}

\author{Zeyou Zhu}
\address{Zeyou Zhu: School of Mathematical Sciences, Fudan University, Shanghai, 200433, China}
\email{zhuzeyou@fudan.edu.cn}

\subjclass[2020]{46B10, 46B28, 47B07, 46B15}
\keywords{Reflexive Banach space, scalar-plus-compact problem, Schauder basis, rapidly increasing sequence}

\begin{document}

\begin{abstract}
\noindent
Argyros and Haydon asked whether an infinite-dimensional reflexive Banach space can have a one-dimensional Calkin algebra. We construct an infinite-dimensional reflexive real Banach space $\frX$ with the following stronger property. Every bounded operator from a closed subspace of $\frX$ into $\frX$ is a compact perturbation of a scalar multiple of the inclusion. In particular, every infinite-dimensional closed subspace of $\frX$ has the scalar-plus-compact property. We use Gowers--Maurey coding to form chains of functionals. Each admissible chain length contributes a separate seminorm to the $\ell_2$-sum defining the norm. The key block estimate uses the method of Odell and Schlumprecht to select nearly orthogonal vectors. 
\end{abstract}

\maketitle

\section{Introduction}\label{s1}

Let $\frE$ be an infinite-dimensional Banach space over $\F=\R$ or $\C$. Denote by $\ops(\frE)$ the algebra of bounded linear operators on $\frE$, by $\cpt(\frE)$ its closed ideal of compact operators, and by $I_{\frE}$ the identity. The closed unit ball $B_{\frE}=\{z\in \frE:\|z\|\le1\}$ is not compact. Thus in the Calkin algebra~\cite{Calkin1941} we have
\[
  [I_{\frE}]=I_{\frE}+\cpt(\frE)\ne0\quad\text{in } \ops(\frE)/\cpt(\frE).
\]
Can this one element span the whole quotient?

In 1960 Thorp~\cite{Thorp1960} asked whether the compact operators between two spaces could form a proper complemented subspace of the bounded operators. For operators on a single space, the smallest possible positive codimension is one. The question of attaining this minimum was already in circulation when Lindenstrauss listed it first in his 1976 survey~\cite[Q.1]{Lindenstrauss1976}.

\begin{problem}[Lindenstrauss, 1976]\label{prob:scalar}
Does there exist an infinite-dimensional Banach space $\frE$ such that
\[
 \ops(\frE)=\F I_{\frE}\oplus \cpt(\frE)?
\]
\end{problem}

A space with this decomposition has the \emph{scalar-plus-compact property}. Indeed,
\[
 \dim\bigl(\ops(\frE)/\cpt(\frE)\bigr)=1
 \iff \ops(\frE)/\cpt(\frE)=\F[I_{\frE}]
 \iff \ops(\frE)=\F I_{\frE}\oplus \cpt(\frE).
\]
In this case $\lambda I_{\frE}+K\mapsto K$ is a bounded projection onto $\cpt(\frE)$. Lindenstrauss also pointed out a consequence for invariant subspaces. If $T=\lambda I_{\frE}+K$ and $\frF$ is a closed linear subspace of $\frE$, then
\[
 T(\frF)\subseteq \frF\quad\Longleftrightarrow\quad K(\frF)\subseteq \frF .
\]
The theorem of Aronszajn and Smith~\cite{AronszajnSmith1954} on compact operators therefore gives a nontrivial invariant subspace for every operator on $\frE$.

\paragraph{Operators on subspaces.}
A projection already places a restriction on the geometry of $\frE$. If $\frE=\frE_1\oplus \frE_2$ and $\Pi_{\frE}$ is the projection onto $\frE_1$ along $\frE_2$, then
\[
 (\Pi_{\frE}-\lambda I_{\frE})z
 =\begin{cases}
    (1-\lambda)z,& z\in\frE_1,\\
    -\lambda z,& z\in\frE_2.
  \end{cases}
\]
If both summands are infinite dimensional, compactness of $\Pi_{\frE}-\lambda I_{\frE}$ would force both $\lambda=1$ and $\lambda=0$.

For an infinite-dimensional closed subspace $\frY\subseteq \frE$ let $\iota_{\frY,\frE}:\frY\to \frE$ be the inclusion. Write $\ops(\frY,\frE)$ and $\cpt(\frY,\frE)$ for the bounded and compact operators from $\frY$ to $\frE$, respectively. Since $B_{\frY}$ is not relatively compact in $\frE$, the sum
\[
 \F\iota_{\frY,\frE}\oplus \cpt(\frY,\frE)\subseteq \ops(\frY,\frE)
\]
is direct. If $0<\dim\frY<\infty$, then $\iota_{\frY,\frE}$ itself is compact and the scalar is not unique. Argyros~\cite{Argyros2014} asked for equality for every infinite-dimensional closed $\frY$ in some separable space $\frE$. Can $\frE$ also be reflexive? Applying the equality to $\iota_{\frY,\frE}\Pi_{\frY}$ for a projection $\Pi_{\frY}$ on $\frY$ rules out a decomposition of $\frY$ into two infinite-dimensional closed summands. Thus $\frE$ would have to be hereditarily indecomposable (HI).

Gowers and Maurey~\cite{GowersMaurey1993} constructed the first HI space in 1993 in their solution of the unconditional basic sequence problem. Their space was reflexive. Recall that a bounded operator is \emph{strictly singular} if it is bounded below on no infinite-dimensional subspace of its domain. Write $\mathcal S(\frY,\frE)$ for the class of such operators and $\mathcal S(\frE)=\mathcal S(\frE,\frE)$. For a complex HI space $\frE$, Gowers and Maurey proved the first equality below. Ferenczi~\cite{Ferenczi1997} proved the second for every infinite-dimensional closed $\frY\subseteq \frE$.
\[
 \ops(\frE)=\C I_{\frE}\oplus\mathcal S(\frE),\quad
 \ops(\frY,\frE)=\C\iota_{\frY,\frE}\oplus\mathcal S(\frY,\frE).
\]
 Gowers~\cite{Gowers1999} constructed a strictly singular noncompact operator from a subspace of the Gowers--Maurey space $\frX_{\mathrm{GM}}$ into $\frX_{\mathrm{GM}}$. Androulakis and Schlumprecht~\cite{AndroulakisSchlumprecht2001} subsequently constructed such an operator on $\frX_{\mathrm{GM}}$ itself.

Gowers~\cite[pp.~111--112]{Gowers1999} suggested that every infinite-dimensional reflexive space $\frE$ might admit a closed subspace $\frY$ and an operator
\[
 T\in \ops(\frY,\frE)\setminus\bigl(\F\iota_{\frY,\frE}+\cpt(\frY,\frE)\bigr).
\]
In 2003 Schlumprecht~\cite[Q2--Q3]{Schlumprecht2003} posed the operator question for arbitrary infinite-dimensional Banach spaces and discussed domination of basic sequences. Androulakis, Odell, Schlumprecht and Tomczak-Jaegermann~\cite{AndroulakisOdellSchlumprechtTomczakJaegermann2005} and Androulakis and Sanacory~\cite{AndroulakisSanacory2008} gave sufficient conditions in terms of spreading models.

In the block argument below it is essential to separate $y_i$ from the entire line through $x_i$. For instance, if $\|x_i\|=1$ and $y_i=-x_i$, then $\|y_i-x_i\|=2$ but $\dist(y_i,\R x_i)=0$, and the assignment is the restriction of $-I$.

\paragraph{The reflexive problem.}
Argyros and Haydon~\cite{ArgyrosHaydon2011} answered Problem~\ref{prob:scalar} affirmatively. Combining the Bourgain--Delbaen construction~\cite{BourgainDelbaen1980} with methods developed for HI spaces, they obtained a real HI space $\ahspace$ with
\[
 \ops(\ahspace)=\R I_{\ahspace}\oplus \cpt(\ahspace),
 \quad \ahspace^*\simeq\ell_1 .
\]
The dual is nonreflexive, so the space itself cannot be reflexive. In the final section of their 2011 paper, Argyros and Haydon~\cite[\S10.5]{ArgyrosHaydon2011} asked whether a reflexive example exists.

For both the real and complex versions of $\ahspace$, Kania and Laustsen~\cite[Theorem~1.2]{KaniaLaustsen2017} proved the inclusion formula for a particular infinite-codimensional subspace $\frY$ with $\frY^*\simeq\ell_1$. They credit Argyros with the construction of $\frY$. Manoussakis, Pelczar-Barwacz and Świętek~\cite{ManoussakisPelczarBarwaczSwietek2017} constructed a scalar-plus-compact space saturated with unconditional basic sequences. On the closed span of any such sequence the even-coordinate projection gives precisely the obstruction above. Argyros and Motakis~\cite{ArgyrosMotakis2019} constructed a scalar-plus-compact space containing no infinite-dimensional reflexive subspace.

To measure what remains of the strictly singular operators modulo the compact ones, put $\mathcal J_{\frY}=\mathcal S(\frY)/\cpt(\frY)$. In 2014 Argyros and Motakis~\cite{ArgyrosMotakis2014} constructed a reflexive HI space $\ispSpace$ with the hereditary invariant subspace property. For every infinite-dimensional closed subspace $\frY$ of this space,
\[
 \ops(\frY,\ispSpace)=\R\iota_{\frY,\ispSpace}\oplus\mathcal S(\frY,\ispSpace),
 \quad \mathcal J_{\frY}^3=0,\quad \mathcal J_{\frY}\ne0 .
\]
Here $\mathcal J_{\frY}^3=0$ means that the product of any three strictly singular operators on $\frY$ is compact. For their spaces indexed by well-founded trees~\cite[Theorem~A]{ArgyrosMotakis2016}, two factors suffice. Every infinite-dimensional closed subspace $\frY$ satisfies $\mathcal J_{\frY}^2=0$ and $\mathcal J_{\frY}\ne0$. In both constructions $\mathcal S(\frY)$ is nonseparable. The ideal $\cpt(\frY)$ embeds isometrically into the separable space $C((B_{\frY},\mathrm{weak}),\frY)$ since $B_{\frY}$ is weakly compact and metrizable. The inclusion formula with compact remainder would force $\mathcal J_{\frY}=0$. For if $A=\lambda I_{\frY}+K$ is strictly singular and $K$ is compact, then
\[
 \lambda I_{\frY}=A-K\in\mathcal S(\frY)\quad\Longrightarrow\quad\lambda=0 .
\]

\begin{remark}[Two extremes of the invariant subspace problem]\label{rem:invariance}
Argyros and Haydon~\cite[\S10.5]{ArgyrosHaydon2011} placed the reflexive question alongside the search for a reflexive space carrying an operator without a nontrivial closed invariant subspace. Enflo announced a Banach space counterexample in 1976 and published the proof in 1987~\cite{Enflo1976,Enflo1987}. Read's independent construction~\cite{Read1984} was followed by his example on $\ell_1$~\cite{Read1985} and later by a strictly singular example~\cite{Read1999}.

For $T\in \ops(\frE)$ on a complex space, write $\operatorname{Lat}T$ for its closed invariant subspaces and $\{T\}'=\{A\in \ops(\frE):AT=TA\}$ for its commutant. The closed subspaces invariant under the entire commutant form
\[
 \operatorname{HLat}T=\bigcap_{A\in\{T\}'}\operatorname{Lat}A\subseteq\operatorname{Lat}T.
\]
Taking the closed linear span of each orbit gives
\begin{align*}
 \operatorname{Lat}T=\{0,\frE\}
 &\iff \overline{\{\pi(T)x:\pi\in\C[t]\}}=\frE\quad(x\ne0),\\
 \operatorname{HLat}T=\{0,\frE\}
 &\iff \overline{\{Ax:A\in\{T\}'\}}=\frE\quad(x\ne0).
\end{align*}

On a complex scalar-plus-compact space, $K=T-\lambda I_{\frE}$ is compact for some $\lambda$ and commutes with $T$. If $T$ is nonscalar, $K\ne0$. Lomonosov's theorem~\cite{Lomonosov1973} gives
\[
 T\notin\C I_{\frE},\quad 0\ne K\in \cpt(\frE),\quad TK=KT
 \quad\Longrightarrow\quad \{0,\frE\}\subsetneq\operatorname{HLat}T\subseteq\operatorname{Lat}T .
\]
Thus at one extreme every nonzero vector is cyclic for a single operator. At the other, every operator has a proper nonzero closed invariant subspace.
\end{remark}

\Needspace{10\baselineskip}
\paragraph{The main result.}
We return to the question of Argyros and Haydon, allowing the domain to vary as in the work of Gowers and Schlumprecht.

\begin{theorem}\label{thm:main}
The completion $\frX$ defined in Section~\ref{s4} is an infinite-dimensional reflexive real Banach space with a bimonotone Schauder basis. For every infinite-dimensional closed subspace $\frY\subseteq \frX$,
\begin{equation}\label{1.1}
 \ops(\frY,\frX)=\R\,\iota_{\frY,\frX}\oplus \cpt(\frY,\frX),\quad \iota_{\frY,\frX}y=y .
\end{equation}
The complexification $\frX_\C=\frX+\mathrm i \frX$ is reflexive, and
\[
 \ops(\frX)=\R I_{\frX}\oplus \cpt(\frX),\quad \ops(\frX_\C)=\C I_{\frX_\C}\oplus \cpt(\frX_\C).
\]
\end{theorem}

For $A\in \ops(\frY)$, apply \eqref{1.1} to $\iota_{\frY,\frX}A$. Since $\frY$ is closed in $\frX$,
\[
 \iota_{\frY,\frX}(A-\lambda I_{\frY})\in \cpt(\frY,\frX)
 \ \Longrightarrow\ A-\lambda I_{\frY}\in \cpt(\frY).
\]
In particular, $\dim(\ops(\frY)/\cpt(\frY))=1$ for every infinite-dimensional closed real subspace $\frY$ of $\frX$. Formula~\eqref{1.1} answers Schlumprecht's question~\cite[Q2]{Schlumprecht2003} in the negative over the reals. The complex assertion concerns operators on $\frX_\C$ itself.

\paragraph{The block estimate.}
We work over $\R$ until the complexification step. Write $\N=\{1,2,\ldots\}$, let $c_{00}(\Omega)$ denote the finitely supported scalar families on an index set $\Omega$, and put $\supp x=\{i:x(i)\ne0\}$. For $a=(a_i)\in c_{00}(\N)$ write $\|a\|_\infty=\sup_i|a_i|$. For a basic sequence $(x_i)$ put $[x_i]=\cspan{x_i:i\in\N}$. Given a sequence $(y_i)$ in a Banach space $\frE$, the assignment $x_i\mapsto y_i$ extends to a bounded operator from $[x_i]$ into $\frE$ if and only if
\[
 \sup_{a\in c_{00}(\N)\setminus\{0\}}
 \frac{\bigl\|\sum_i a_i y_i\bigr\|}{\bigl\|\sum_i a_i x_i\bigr\|}<\infty .
\]
Indeed, the supremum is the norm of the map on the algebraic span. Under the separation hypothesis below we make the quotient arbitrarily large on every tail.

For nonempty finite subsets of an ordered set write $\mathcal I<\mathcal I^\prime$ if $\max\mathcal I<\min\mathcal I^\prime$. We order vectors and functionals by their supports. A block sequence is supported on successive finite intervals. For successive block pairs $(x_i,y_i)$ a single interval $I_i\subset\N$ supports both vectors and $I_1<I_2<\cdots$. Let $P_I$ denote restriction to an interval $I\subseteq\N$, with zeros off $I$. The admissible chain lengths and their weights are
\[
 D=\{2^{4j}:j\ge6\},\quad r_d=d^{-1/4}\quad(d\in D).
\]

\begin{theorem}\label{thm:block}
Let $(x_i,y_i)$ be successive block pairs in $\frX$. Suppose that for some $B,\eta>0$,
\begin{equation}\label{1.2}
 \|x_i\|=1,\quad \|y_i\|\le B,\quad \dist(y_i,\R x_i)\ge\eta
 \quad(i\in\N),
\end{equation}
where $\dist(y_i,\R x_i)=\inf_{t\in\R}\|y_i-tx_i\|$.
There is a constant $b>0$ such that for every $N\in D$ and $m\in\N$ there exists $a=(a_i)\in c_{00}(\N)$ with $a_i\ge0$, $\min\supp a>m$, $\|a\|_\infty\le1$, $\sum_i a_i^2=N$ and
\begin{equation}\label{1.3}
 \Bigl\|\sum_i a_ix_i\Bigr\|\le80\sqrt N,\quad
 \Bigl\|\sum_i a_iy_i\Bigr\|\ge2bN^{3/4}.
\end{equation}
\end{theorem}

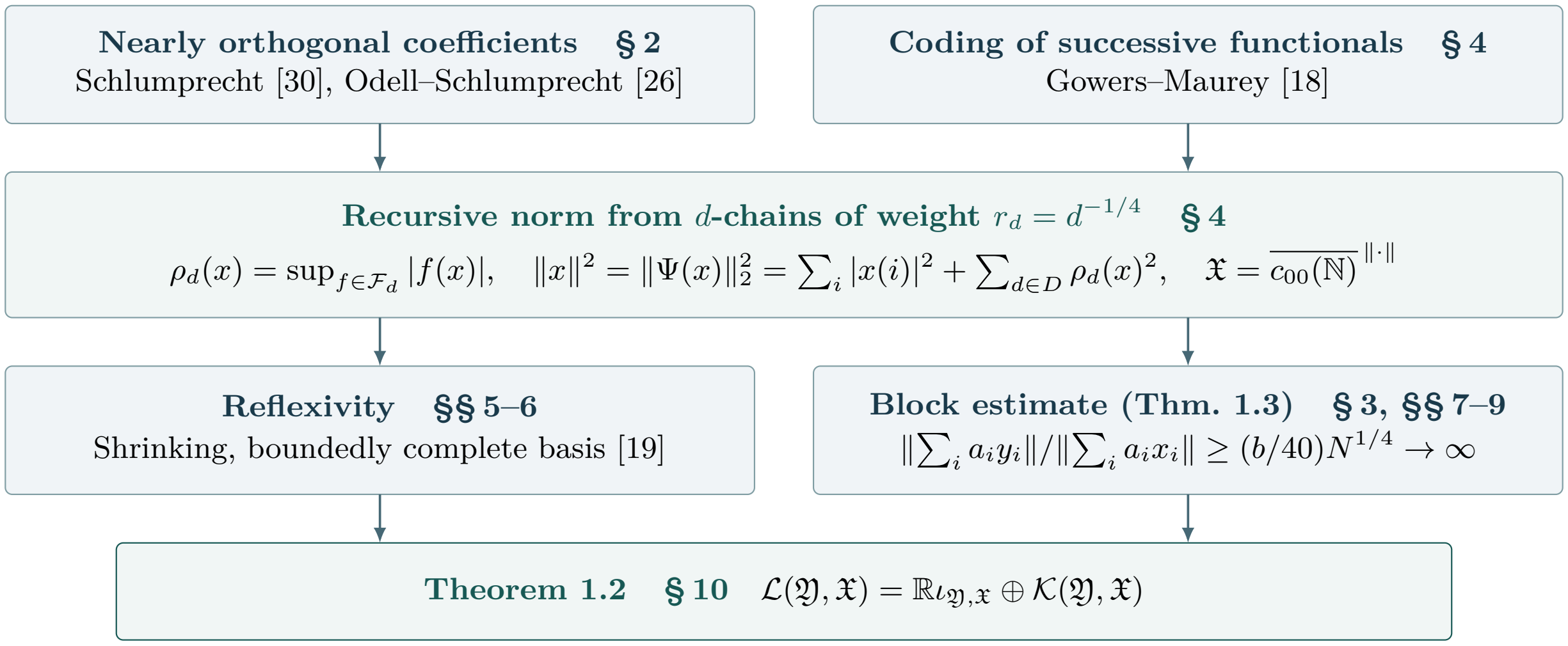
\begin{figure}[!htbp]
\begingroup
\renewcommand{\baselinestretch}{1}\selectfont
\renewcommand{\arraystretch}{1}
\centering
\resizebox{0.995\linewidth}{!}{%
\begin{tikzpicture}[x=1bp,y=-1bp,
 box/.style={draw=border,rounded corners=2pt,align=center,minimum width=216bp, minimum height=34bp,inner sep=3bp,font=\footnotesize},
 flow/.style={draw=arrow,line width=.68pt,-{Latex[length=4.4pt,width=3.7pt]}},
 lab/.style={text=ink}]
\node[box,fill=cool] (coeff) at (0,0)
 {\textcolor{ink}{\bfseries Nearly orthogonal coefficients\quad \sx{2}}\\
 Schlumprecht \cite{Schlumprecht1991}, Odell--Schlumprecht \cite{OdellSchlumprecht1994}};
\node[box,fill=cool] (code) at (233,0)
 {\textcolor{ink}{\bfseries Coding of successive functionals\quad \sx{4}}\\
 Gowers--Maurey \cite{GowersMaurey1993}};
\node[box,fill=wash,minimum width=449bp,minimum height=42bp] (norm) at (116.5,52)
 {\textcolor{teal}{\bfseries Recursive norm from $d$-chains of weight $r_d=d^{-1/4}$\quad \sx{4}}\\[2pt]
 $\semid_d(x)=\sup_{f\in \tests_d}|f(x)|,\quad
 \nm{x}^2=\nm{\profile(x)}_2^2=\sum_i|x(i)|^2+\sum_{d\in D}\semid_d(x)^2,\quad
 \frX=\overline{c_{00}(\N)}^{\,\nm{\cdot}}$};
\node[box,fill=cool,minimum height=37bp] (reflex) at (0,105.5)
 {\textcolor{ink}{\bfseries Reflexivity\quad \S\S\,\ref{s5}--\ref{s6}}\\[1pt]
 Shrinking, boundedly complete basis \cite{James1950}};
\node[box,fill=cool,minimum height=37bp] (block) at (233,105.5)
 {\textcolor{ink}{\bfseries Block estimate (Thm.~\ref{thm:block})\quad \sx{3}, \S\S\,\ref{s7}--\ref{s9}}\\[1pt]
 $\nm{\sum_i a_i y_i}/\nm{\sum_i a_i x_i}\ge (b/40)N^{1/4}\to\infty$};
\node[box,fill=wash,draw=teal,minimum width=385bp,minimum height=28bp] (goal) at (116.5,152)
 {\textcolor{teal}{\bfseries Theorem \ref{thm:main}\quad \sx{10}}\quad
 $\ops(\frY,\frX)=\R\iota_{\frY,\frX}\oplus \cpt(\frY,\frX)$};
\foreach \x in {0,233} {
 \draw[flow] (\x,17) -- (\x,31);
 \draw[flow] (\x,73) -- (\x,87);
 \draw[flow] (\x,124) -- (\x,138);
}
\end{tikzpicture}}
\endgroup
\caption{Construction of $\frX$ and proof of Theorem~\ref{thm:main} for infinite-dimensional closed $\frY\subseteq\frX$. Section~\ref{s8} uses the finite selection in \sx{3}. The separation argument in \sx{7} draws on Argyros and Haydon~\cite{ArgyrosHaydon2011}.}
\label{fig:logic}
\end{figure}

For fixed $m$ the resulting coefficients $a=a(N,m)$ give
\[
 \frac{\bigl\|\sum_i a_i y_i\bigr\|}{\bigl\|\sum_i a_i x_i\bigr\|}
 \ge \frac{2bN^{3/4}}{80\sqrt N}
 =\frac b{40}N^{1/4}\longrightarrow\infty
 \quad(N\to\infty,\ N\in D).
\]
One chain of functionals suffices for the lower estimate. The upper estimate must hold against every chain, including the one chosen for the lower estimate. Figure~\ref{fig:logic} shows how these two uses of the norm enter the proof.

\paragraph{Coefficients and coding.}
Let $\Gamma$ be a countably infinite set ordered as in Section~\ref{s4}. Write $Q_E$ for coordinate restriction to $E\subseteq\Gamma$, with zeros elsewhere. On $\Gamma$ we use Schlumprecht's arbitrarily distortable space $\frS$~\cite{Schlumprecht1991}. Its implicit norm follows the approach of Figiel and Johnson~\cite{FigielJohnson1974} to the dual of Tsirelson's space~\cite{Tsirelson1974}. For finitely supported $\mathbf u\in \frS$ and any $\mathbf v\in \frS^*$ put
\[
 (\mathbf u\odot\mathbf v)(\gamma)
   =\mathbf u(\gamma)\mathbf v(e^\Gamma_\gamma),\quad \gamma\in\Gamma,
\]
where $e^\Gamma_\gamma$ is the unit vector at $\gamma$. The positive factorization used here goes back to Lozanovskii~\cite{Lozanovskii1969} and Gillespie~\cite{Gillespie1981}. Odell and Schlumprecht~\cite[\S3]{OdellSchlumprecht1994} credit Maurey with the entropy argument and Tomczak-Jaegermann with the idea of taking square roots of these products. Section~\ref{s2} uses normalized square roots to construct sets $\coeffs_h$ of nonnegative unit vectors in $\ell_2(\Gamma)$, one for each label $h\in\N$. By Proposition~\ref{p2.4},
\[
 c\in \coeffs_h,\quad c'\in \coeffs_{h'},\quad h\ne h'
 \quad\Longrightarrow\quad 0\le\langle c,c'\rangle\le2^{-\min(h,h')}.
\]
The selection length in Lemma~\ref{l3.1} is independent of the supports. This lets us fix the number of candidates before passing to a subsequence in Proposition~\ref{p6.2}.

The coding follows Gowers and Maurey~\cite{GowersMaurey1993} and the earlier work of Maurey and Rosenthal~\cite{MaureyRosenthal1977}. An admissible group $G$ of label $h$ combines previously available functionals into $g_G$ with coefficients bounded in modulus by $2c$ for some $c\in \coeffs_h$. In a chain each new label records the length and all preceding groups. With $P_I^*f=f\circ P_I$, a typical member of the test family $\tests_d$ and the corresponding seminorm are
\[
 f=P_I^*\Bigl(r_d\sum_{j=1}^d g_{G_j}\Bigr),
 \quad \semid_d(x)=\sup_{f\in \tests_d}|f(x)|.
\]
The map $\profile\colon \frX\to\ell_2(\Gamma)$ records the coordinate moduli and these seminorms in separate positions of $\Gamma$. Thus
\[
 \profile(x)=\bigl((|x(i)|)_i,(\semid_d(x))_{d\in D}\bigr),\quad
 \|x\|^2=\|\profile(x)\|_2^2=\|x\|_2^2+\sum_{d\in D}\semid_d(x)^2.
\]

\paragraph{Reflexivity.}
Lemma~\ref{l5.1} rules out a nonzero norm limit of $\profile(x_i)$ along a bounded block sequence. Applying this to differences of bounded partial sums gives bounded completeness in Proposition~\ref{p5.2}. If the basis were not shrinking, some $f\in B_{\frX^*}$ would satisfy $f(x_i)>\eta_0>0$ on a normalized block sequence. After passing to a subsequence as in Lemma~\ref{l5.3}, use Proposition~\ref{p6.2} with $k$ coefficients equal to $k^{-1/2}$. For the resulting set $F$ of $k$ indices,
\[
 k\eta_0<f\Bigl(\sum_{i\in F}x_i\Bigr)
 \le\Bigl\|\sum_{i\in F}x_i\Bigr\|\le3\sqrt k,
\]
which fails for $k>(3/\eta_0)^2$. James's criterion~\cite{James1950} now gives reflexivity. Corollary~\ref{c6.3} includes the direct argument.

\paragraph{The same coefficients for both sequences.}
Following the separation argument of Argyros and Haydon~\cite[\S7]{ArgyrosHaydon2011}, we separate the two members of each pair in~\eqref{1.2}. After passing to a subsequence, Section~\ref{s7} gives successive intervals $E_i\subset\Gamma$, a constant $b>0$ and functionals $\phi_i$ supported on $I_i\subset\N$ such that
\[
 \phi_i(x_i)=0,\quad \phi_i(y_i)\ge4b.
\]
The coefficient vector $\alpha_i$ of $\phi_i$ in~\eqref{7.4} and the vector $\xi_i=Q_{E_i}\profile(x_i)$ are supported on the same interval $E_i$. By~\eqref{7.1} and~\eqref{7.4}, $4b\le\|\xi_i\|_2\le1$ and $\|\alpha_i\|_2\le1$. Taking squares coordinatewise gives the probability vector
\[
 \mu_i=\frac{\xi_i^2+\alpha_i^2}
                 {\|\xi_i\|_2^2+\|\alpha_i\|_2^2}.
\]
Since the denominator is at most $2$ and the $E_i$ are disjoint, for finitely supported $a_i\ge0$ we have
\[
 \Bigl(\sum_i a_i\xi_i\Bigr)^2\le2\sum_i a_i^2\mu_i,\quad
 \Bigl(\sum_i a_i\alpha_i\Bigr)^2\le2\sum_i a_i^2\mu_i .
\]
This is why a single choice of coefficients can control both sequences.

For $N\in D$, the two selections in Section~\ref{s8} and the recursion in Lemma~\ref{l9.1} give successive index sets $A_j$, coefficients $a_i$ and an admissible $N$-chain $(G_j)_{j=1}^N$. Put
\[
 z_j=\sum_{i\in A_j}a_i x_i,\quad
 \widehat z_j=\sum_{i\in A_j}a_i y_i,\quad g_j=g_{G_j}.
\]
Then $\|z_j\|\le9$, $|g_j(z_j)|<1/N$ and $g_j(\widehat z_j)>2b$. For $\boldsymbol z=\sum_{j=1}^N z_j$ and $\widehat{\boldsymbol z}=\sum_{j=1}^N \widehat z_j$, disjointness of the supporting intervals gives
\[
 \|\widehat{\boldsymbol z}\|\ge \semid_N(\widehat{\boldsymbol z})
 \ge r_N\sum_{j=1}^N g_j(\widehat z_j)>2bN^{3/4}.
\]
For $\boldsymbol z$, Proposition~\ref{p8.2} controls unequal labels. Lemma~\ref{l4.3} identifies the groups at common labels up to one possible exception. Summing over all chain lengths in Lemma~\ref{l9.2} gives
\[
 \frac{31}{32}\|\boldsymbol z\|
 \le (9+\sqrt{162})\sqrt N+1+10\sqrt6+28r_N
 <\frac{31}{32}\cdot80\sqrt N .
\]

\paragraph{From blocks to compactness.}
For a bounded operator $T$ on the real space $\ahspace$ and a rapidly increasing sequence $(x_i^{\rm AH})$, Argyros and Haydon~\cite[Prop.~7.3 and Thm.~7.4]{ArgyrosHaydon2011} first proved $\dist(Tx_i^{\rm AH},\R x_i^{\rm AH})\to0$ and then used sums of pairs to obtain a single scalar. Here the corresponding tests are normalized weakly null sequences. In what follows, a sequence $x_i$ is called a weakly null sequence if $x_i$ converges to $0$ weakly.  For $(u_i)$ in $\frY$, $u_i\rightharpoonup0$ means $f(u_i)\to0$ for every $f\in \frY^*$.

Take $T\in \ops(\frY,\frX)$ and a normalized weakly null sequence $(u_i)$ in $\frY$. If $\dist(Tu_i,\R u_i)$ stays bounded away from zero on a subsequence, simultaneous truncation of $u_i$ and $Tu_i$ gives pairs satisfying~\eqref{1.2} with
\[
 \sum_i\|u_i-x_i\|<1,\quad \sum_i\|Tu_i-y_i\|<1 .
\]
The truncated vectors $x_i$ need not belong to $\frY$. We apply $T$ to the original vectors $u_i$. By~\eqref{1.3} and $\|a\|_\infty\le1$,
\[
 2bN^{3/4}-1\le\Bigl\|T\sum_i a_iu_i\Bigr\|
 \le\|T\|(80\sqrt N+1)\quad(N\in D).
\]
Division by $N^{3/4}$ and passage to the limit give $2b\le0$, a contradiction. Hence $\dist(Tu_i,\R u_i)\to0$. By interlacing two sequences and testing their normalized sums, Lemma~\ref{l10.2} gives a common scalar $\lambda=\lambda(T)$. Since $\frY$ is reflexive,
\[
 \bigl[\ \|Tu_i-\lambda u_i\|\to0
       \text{ for every weakly null }(u_i)\subset\frY\ \bigr]
 \ \Longrightarrow\ T-\lambda\iota_{\frY,\frX}\in\cpt(\frY,\frX).
\]

\Needspace{24\baselineskip}
\FloatBarrier

\noindent\textit{Organization.}\quad
Section~\ref{s2} constructs the nearly orthogonal coefficient sets and Section~\ref{s3} proves the finite selection lemma. Section~\ref{s4} defines the norm. Sections~\ref{s5} and~\ref{s6} establish bounded completeness and shrinking, respectively. Section~\ref{s7} separates the block pairs, Section~\ref{s8} selects averages for a prescribed label, and Section~\ref{s9} compares chains and proves Theorem~\ref{thm:block}. Section~\ref{s10} deduces the inclusion formula and treats the complexification, completing the proof of Theorem~\ref{thm:main}.

\setlength{\abovedisplayskip}{5.6pt plus 2pt minus 1pt}
\setlength{\belowdisplayskip}{5.6pt plus 2pt minus 1pt}
\setlength{\abovedisplayshortskip}{0pt plus 2pt}
\setlength{\belowdisplayshortskip}{4pt plus 2pt minus 1pt}
\section{Almost orthogonal sets of coefficients}
\label{s2}

Use the order on $\Gamma$ from Section~\ref{s4}. Here $Q_E$ restricts vectors in $c_{00}(\Gamma)$ to intervals $E$ of $\Gamma$. Set $\vp(t)=\log_2(1+t)$ for $t\ge 0$. For $\mathbf u\in c_{00}(\Gamma)$ define $s_0(\mathbf u)=\|\mathbf u\|_\infty$ and
\[
s_{n+1}(\mathbf u)=\max\Bigl\{s_n(\mathbf u),\ \sup_{\substack{m\ge2\\ E_1<\cdots<E_m}}\frac{1}{\vp(m)}\sum_{j=1}^m s_n(Q_{E_j}\mathbf u)\Bigr\}.
\]
The $E_j$ are nonempty finite intervals. By induction $s_n$ is a norm, $s_n(\mathbf u)=s_n(|\mathbf u|)$, $0\le\mathbf u\le\mathbf u^\prime$ implies $s_n(\mathbf u)\le s_n(\mathbf u^\prime)$, and $s_n(\mathbf u)\le\|\mathbf u\|_1$. Let $\frS$ be the completion for $\|\mathbf u\|_{\frS}=\lim_n s_n(\mathbf u)$. In the recursion one may replace the first entry $s_n(\mathbf u)$ of the maximum by $s_0(\mathbf u)$, since the interval term increases with $n$. Taking the supremum over $n$ and using monotone convergence in each finite sum gives
\begin{equation}
\label{2.1}
\|\mathbf u\|_{\frS}=\max\Bigl\{\|\mathbf u\|_\infty,\ \sup_{\substack{m\ge2\\ E_1<\cdots<E_m}}\frac{1}{\vp(m)}\sum_{j=1}^m\|Q_{E_j}\mathbf u\|_{\frS}\Bigr\}.
\end{equation}
Every coordinate projection on $\frS$ is contractive. Also $s_n(e^\Gamma_\gamma)=1$ for every $n$, since at most one $E_j$ contains $\gamma$. If $\mathbf v_1<\cdots<\mathbf v_m$ are finitely supported elements of $B_{\frS^*}$, then
\begin{equation}
\label{2.2}
\Bigl\|\sum_{j=1}^m \mathbf v_j\Bigr\|_{\frS^*}\le \vp(m).
\end{equation}
Indeed, take the interval hulls of their supports in \eqref{2.1}. The case $m=1$ follows from $\vp(1)=1$.

\Needspace{5\baselineskip}
\begin{definition}\label{d2.1}
For $0<\delta<1$ and $n\ge 2$, a positive $(n,\delta)$-average is a nonnegative unit vector $\mathbf u\in c_{00}(\Gamma)$ of the form
\[
\mathbf u=\sum_{k=1}^n \mathbf u^{(k)},\quad 0\le\mathbf u^{(k)},\quad \mathbf u^{(1)}<\cdots<\mathbf u^{(n)},\quad 0<\|\mathbf u^{(k)}\|_{\frS}\le \frac{1+\delta}{n}.
\]
Put $M(t)=2^{36t^2}-1$. A sequence $\mathbf u_1<\cdots<\mathbf u_p$ of positive $(n_i,\delta)$-averages with a common $\delta$ is \emph{rapidly increasing} if
\begin{equation}
\label{2.3}
n_1\ge 10\delta^{-2}M(p/\delta),\quad \delta\sqrt{\vp(n_i)}\ge |\supp \mathbf u_{i-1}|\quad(2\le i\le p).
\end{equation}
\end{definition}
Write $\kappa_i=|\supp \mathbf u_i|$. Since $\kappa_i\ge n_i$ and $\vp(t)\le t$ for $t\ge 1$,
\[
n_{i+1}\ge \vp(n_{i+1})\ge (\kappa_i/\delta)^2>\kappa_i .
\]
Hence $(\kappa_i)$ and $(n_i)$ are increasing, $\vp(n_i)\ge 36p^2$, and $|\supp \mathbf u_j|\le\sqrt{\vp(n_i)}$ whenever $j<i$. Every subsequence of length $k\le p$ satisfies \eqref{2.3} with $k$ in place of $p$.

\begin{lemma}\label{l2.2}
Let $0<\delta<1$ and let $\mathbf u_1<\cdots<\mathbf u_p$ be a rapidly increasing sequence of positive $(n_i,\delta)$-averages satisfying~\eqref{2.3}. Put $U=\sum_{i=1}^p\mathbf u_i$. For every $m\ge2$ and all successive finite intervals $E_1<\cdots<E_m$ we have
\begin{equation}
\label{2.4}
\frac{1}{\vp(m)}\sum_{j=1}^m\|Q_{E_j}U\|_{\frS}\le 2+\frac{4p}{\vp(m)},
\end{equation}
\begin{equation}
\label{2.5}
\|U\|_{\frS}\le \frac{32p}{\vp(p)}.
\end{equation}
\end{lemma}

\begin{proof}
If $n_i>m$, the $n_i$ successive summands of $\mathbf u_i$ meet the $m$ intervals in at most $n_i+m-1$ nonempty pairs. In the ordered list of pairs at least one index increases at every step. Thus
\[
\sum_{j=1}^m\|Q_{E_j}\mathbf u_i\|_{\frS}\le \frac{2(n_i+m-1)}{n_i}\le 4 .
\]
This proves \eqref{2.4} if all $n_i>m$. Otherwise put $t=\max\{i:n_i\le m\}$. By~\eqref{2.3},
\[
 36p^2\le\vp(n_t)\le\vp(m),\quad
 |\supp\mathbf u_i|\le\delta\sqrt{\vp(n_t)}\le\sqrt{\vp(m)}\quad(i<t).
\]
For $i<t$ at most $|\supp\mathbf u_i|$ restrictions are nonzero, each of norm at most one. Use~\eqref{2.1} for $i=t$ and the bound $4$ for the sum of restricted norms when $i>t$. Thus
\[
 \frac1{\vp(m)}\sum_{j=1}^m\|Q_{E_j}U\|_{\frS}
 \le\frac{t-1}{\sqrt{\vp(m)}}+1+\frac{4(p-t)}{\vp(m)}
 \le 2+\frac{4p}{\vp(m)} .
\]

For \eqref{2.5} put $\chi(0)=0$ and $\chi(t)=t/\vp(t)$ for $t>0$. This function is increasing and concave; indeed
\[
\chi''(t)=\frac{(\log 2)\bigl(2t-(t+2)\log(1+t)\bigr)}{(1+t)^2\log^3(1+t)}\le 0,
\]
since the derivative of $(t+2)\log(1+t)-2t$ equals $\log(1+t)-t/(1+t)\ge 0$. Also $\chi(t)/t$ decreases, which covers the endpoint $0$.

Proceed by induction on $p$, starting with $p=1$. For $m\ge p^{1/4}$, $\vp(m)\ge \vp(p)/4$, so \eqref{2.4} gives at most $2+16\chi(p)\le 18\chi(p)$. Suppose $2\le m<p^{1/4}$, so $p>16$. If one interval contains $\supp U$, the test is at most $\|U\|_{\frS}/\vp(2)$. Otherwise put $p_j^\circ=|\{i:\supp\mathbf u_i\subseteq E_j\}|$. The indices counted form a consecutive segment of length less than $p$, and at most two additional supports meet each $E_j$. By induction and concavity,
\[
\frac{1}{\vp(m)}\sum_{j=1}^m\|Q_{E_j}U\|_{\frS}
\le \frac{32\sum_j \chi(p_j^\circ)}{\vp(m)}+\frac{2m}{\vp(m)}
\le \frac{32p}{\vp(m)\vp(p/m)}+\frac{2m}{\vp(m)} .
\]
Here $\vp(p/m)\ge 3\vp(p)/4$ since $1+p^{3/4}\ge(1+p)^{3/4}$, and $\vp(p)\le 2\sqrt p$ for $p\ge 1$ by differentiation. The ratio of the last bound to $32\chi(p)$ is at most
\[
\frac{4}{3\vp(2)}+\frac{p^{-1/4}}{8\vp(2)}
 <\frac{4/3+1/16}{\log_2 3}<1 .
\]
As $\|U\|_\infty\le 1$, \eqref{2.1} implies $\|U\|_{\frS}\le\max\{32\chi(p),\|U\|_{\frS}/\vp(2)\}$, which proves \eqref{2.5}.
\end{proof}

Choose integers $2\le p_1<p_2<\cdots$ and numbers $0<\delta_h<1$ such that
\begin{equation}
\label{2.6}
p_h^{-1/2}\le 2^{-h-6},\quad \frac{p_h}{\vp(p_h)}\ge 512\cdot 4^h,\quad \vp(p_{h+1})\ge p_h .
\end{equation}
Both $\vp(t)$ and $t/\vp(t)$ tend to infinity, so these conditions can be imposed recursively, even on a subsequence of any unbounded increasing sequence of lengths. One may take $\delta_h=2^{-h}$.

For $\mathbf u\in c_{00}(\Gamma)$ and $\mathbf v\in \frS^*$ we use the coordinate product $\mathbf u\odot\mathbf v$ from the introduction. Products, powers, absolute values and positive parts of sequences below are taken coordinatewise.

\begin{definition}\label{d2.3}
For $h\in\N$ let $\coeffs_h$ consist of all vectors
\begin{equation}
\label{2.7}
c=\left(
      \frac{\displaystyle\sum_{i=1}^{p_h}\mathbf u_i\odot\mathbf v_i}
           {\displaystyle\sum_{i=1}^{p_h}\mathbf v_i(\mathbf u_i)}
    \right)^{\!1/2},
\end{equation}
where $(\mathbf u_i)_{i=1}^{p_h}$ is a rapidly increasing sequence of averages satisfying~\eqref{2.3} with $\delta=\delta_h$, $0\le\mathbf v_i\in B_{\frS^*}$, $\supp\mathbf v_i\subseteq\supp\mathbf u_i$ and $\mathbf v_i(\mathbf u_i)\ge 3/4$.
\end{definition}

\begin{proposition}\label{p2.4}
For $c\in \coeffs_h$ one has $\|c\|_2=1$ and $\|c\|_\infty\le 2/\sqrt{p_h}$. For $c\in \coeffs_h$, $c'\in \coeffs_{h'}$ with $h\ne h'$,
\begin{equation}
\label{2.8}
0\le \langle c,c'\rangle\le 2^{-\min(h,h')}.
\end{equation}
\end{proposition}

\begin{proof}
The numerator in \eqref{2.7} has mass equal to the denominator, each coordinate is at most $1$, and the denominator is at least $3p_h/4$. For $h<h'$ put $p=p_h$, $q=p_{h'}$, $U=\sum_{i=1}^p \mathbf u_i$ and $V=\sum_{i=1}^p \mathbf v_i$, using primes for the family of length $q$. By \eqref{2.4} applied to the support hulls of the summands of $V'$,
\[
 V'(U)\le 2\vp(q)+4p\le 6\vp(q),\text{ and }
 V(U')\le\|V\|_{\frS^*}\|U'\|_{\frS}
            \le 32\,\vp(p)\,\frac{q}{\vp(q)} .
\]
The second bound uses \eqref{2.2} and \eqref{2.5}. Since $c^2=(U\odot V)/V(U)$ and $(c')^2=(U'\odot V')/V'(U')$, Cauchy--Schwarz applied to $(U\odot V')^{1/2}$ and $(U'\odot V)^{1/2}$ yields
\[
\langle c,c'\rangle^2\le \frac{V'(U)V(U')}{V(U)V'(U')}\le \frac{1024}{3}\,\frac{\vp(p)}{p}
 \le \frac23\,4^{-h}< 4^{-h}. \qedhere
\]
\end{proof}

\section{A finite selection lemma}
\label{s3}

A probability vector is a nonnegative member of $c_{00}(\Gamma)$ of mass one. We give the finite version of the entropy argument in \cite[Lemma~3.5 and Sublemma~3.6]{OdellSchlumprecht1994}; the length bound is uniform in the supports.

\Needspace{6\baselineskip}
\begin{lemma}\label{l3.1}
For each $m\ge 2$, $0<\delta<1$ and $0<\varepsilon<1/4$ there is an integer $L=L(m,\delta,\varepsilon)$ with the following property. For any successive probability vectors $\mu_1,\dots,\mu_L$ there are an interval $\mathcal I\subseteq\{1,\dots,L\}$ with $|\mathcal I|\ge m$, a positive $(m,\delta)$-average $\mathbf u$ and $0\le\mathbf v\in B_{\frS^*}$ such that
\begin{equation}
\label{3.1}
\supp\mathbf v\subseteq\supp\mathbf u\subseteq\bigcup_{i\in \mathcal I}\supp\mu_i,\quad
\Bigl\|\mathbf u\odot\mathbf v-\frac{1}{|\mathcal I|}\sum_{i\in \mathcal I}\mu_i\Bigr\|_1<\varepsilon .
\end{equation}
In particular $\mathbf v(\mathbf u)>1-\varepsilon$.
\end{lemma}

\begin{proof}
For $0\le\boldsymbol b\in c_{00}(\Gamma)$ set
\[
\mathsf H(\boldsymbol b)=\max_{0\le\boldsymbol f\in B_{\frS^*}}\sum_{\gamma\in\supp\boldsymbol b}\boldsymbol b(\gamma)\log\boldsymbol f(\gamma),\quad \mathsf H(0)=0 .
\]
Here $\log$ is natural and $\log 0=-\infty$. We identify a functional with its coordinates. Coordinate restriction is contractive, so the maximum may be taken on the finite support. The objective is upper semicontinuous on a compact set and is finite at a sufficiently small positive multiple of the indicator of the support; a maximizer is strictly positive there. Positive homogeneity is immediate. Testing each $\boldsymbol b_j$ against a maximizer for their sum gives $\mathsf H(\sum_j\boldsymbol b_j)\le\sum_j\mathsf H(\boldsymbol b_j)$.

For a probability vector $\boldsymbol b$, let $\boldsymbol f$ be such a maximizer supported on $\supp\boldsymbol b$. For $0\le\boldsymbol g\in B_{\frS^*}$, the right derivative at $t=0$ along $(1-t)\boldsymbol f+t\boldsymbol g$ is nonpositive. Consequently
\[
\sum_{\gamma\in\supp\boldsymbol b}\frac{\boldsymbol b(\gamma)\boldsymbol g(\gamma)}{\boldsymbol f(\gamma)}\le \sum_{\gamma\in\supp\boldsymbol b}\boldsymbol b(\gamma)=1 .
\]
Define $\mathbf w(\gamma)=\boldsymbol b(\gamma)/\boldsymbol f(\gamma)$ on $\supp\boldsymbol b$ and zero elsewhere. By unconditionality the same bound applies to $|\boldsymbol g(\mathbf w)|$ for arbitrary $\boldsymbol g\in B_{\frS^*}$. Thus $\|\mathbf w\|_{\frS}=\boldsymbol f(\mathbf w)=1$ and $\mathbf w\odot\boldsymbol f=\boldsymbol b$.

Choose $\tau_0>0$ and $k_*\in\N$ such that
\begin{equation}
\label{3.2}
4\sqrt{m\tau_0}<\varepsilon,\quad (1-2\sqrt{m\tau_0})^{-1}\le 1+\delta,\quad \log\vp(m^{k_*})<k_*\tau_0 .
\end{equation}
This is possible since $\log(1+k_*\log_2 m)/k_*\to 0$ and $\vp(m^{k_*})\le 1+k_*\log_2 m$. Set $L=m^{k_*}$. Take maximizers $\boldsymbol f_i$ supported on $\supp\mu_i$. By \eqref{2.2}, $\vp(L)^{-1}\sum_i\boldsymbol f_i\in B_{\frS^*}$. Testing at this functional gives
\begin{equation}
\label{3.3}
0\le\sum_{i=1}^L \mathsf H(\mu_i)-\mathsf H\Bigl(\sum_{i=1}^L\mu_i\Bigr)\le L\log\vp(L)<k_*L\tau_0 .
\end{equation}

Partition $\{1,\dots,L\}$ successively into $m$ equal consecutive intervals at each node, stopping at singletons. For an internal node $\mathcal I$ with children $\mathcal I^{(1)},\dots,\mathcal I^{(m)}$ of size $s_{\mathcal I}$, put $\boldsymbol b_j=s_{\mathcal I}^{-1}\sum_{i\in \mathcal I^{(j)}}\mu_i$ and
\[
\mathcal E(\mathcal I)=\sum_{j=1}^m \mathsf H(\boldsymbol b_j)-\mathsf H\Bigl(\sum_{j=1}^m\boldsymbol b_j\Bigr).
\]
The left difference in \eqref{3.3} is $\sum_{\mathcal I}s_{\mathcal I}\mathcal E(\mathcal I)$, by cancellation between successive levels. At each of the $k_*$ internal levels $\sum_{\mathcal I}m s_{\mathcal I}=L$. There is a node with $\mathcal E(\mathcal I)\le m\tau_0$.

Fix that node. Factor $\boldsymbol b_j=\mathbf w_j\odot\mathbf w_j^*$ as above, with $\|\mathbf w_j\|_{\frS}=\|\mathbf w_j^*\|_{\frS^*}=1$. Take a maximizer $\mathbf v$ for $\sum_j\boldsymbol b_j$ supported on the union of the $m$ supports. Write $\boldsymbol q_j=\mathbf w_j\odot\mathbf v$. Then $\|\boldsymbol q_j\|_1\le 1$ and
\[
\begin{aligned}
 0&\le\sum_{\gamma\in\supp\boldsymbol b_j}
     \boldsymbol b_j(\gamma)\log\frac{\boldsymbol b_j(\gamma)}{\boldsymbol q_j(\gamma)}\\
  &=\mathsf H(\boldsymbol b_j)-
     \sum_{\gamma\in\supp\boldsymbol b_j}\boldsymbol b_j(\gamma)\log\mathbf v(\gamma)
     \le\mathcal E(\mathcal I).
\end{aligned}
\]
The first inequality follows from maximality of $\mathbf w_j^*$. Summing the middle expression over $j$ gives $\mathcal E(\mathcal I)$, proving the last inequality. Using $-\log t\ge 2(1-\sqrt t)$ gives
\[
\|\sqrt{\boldsymbol b_j}-\sqrt{\boldsymbol q_j}\|_2^2\le 2-2\langle\sqrt{\boldsymbol b_j},\sqrt{\boldsymbol q_j}\rangle\le m\tau_0,
\]
and
\[
\|\boldsymbol b_j-\boldsymbol q_j\|_1\le \|\sqrt{\boldsymbol b_j}-\sqrt{\boldsymbol q_j}\|_2\bigl(\|\sqrt{\boldsymbol b_j}\|_2+\|\sqrt{\boldsymbol q_j}\|_2\bigr)\le 2\sqrt{m\tau_0}.
\]
Put $c_{\mathrm{av}}=\|\sum_j\mathbf w_j\|_{\frS}$. Then
\[
m(1-2\sqrt{m\tau_0})\le\sum_j\|\boldsymbol q_j\|_1=\mathbf v\Bigl(\sum_j\mathbf w_j\Bigr)\le c_{\mathrm{av}}\le m .
\]
It follows that $\mathbf u=c_{\mathrm{av}}^{-1}\sum_j\mathbf w_j$ is a positive $(m,\delta)$-average. Since $|\mathcal I|=m s_{\mathcal I}$,
\[
\begin{aligned}
 \Bigl\|\mathbf u\odot\mathbf v-\frac1m\sum_j\boldsymbol b_j\Bigr\|_1
 &\le\left(\frac1{c_{\mathrm{av}}}-\frac1m\right)\sum_j\|\boldsymbol q_j\|_1
      +\frac1m\sum_j\|\boldsymbol q_j-\boldsymbol b_j\|_1\\
 &\le 1-\frac{c_{\mathrm{av}}}m+2\sqrt{m\tau_0}
 \le4\sqrt{m\tau_0}<\varepsilon .
\end{aligned}
\]
This proves \eqref{3.1}. Summing its coordinates gives $\mathbf v(\mathbf u)>1-\varepsilon$.
\end{proof}

\begin{corollary}\label{c3.2}
Each $\coeffs_h$ contains a vector supported after any prescribed finite initial segment of $\Gamma$.
\end{corollary}

\begin{proof}
Fix $p=p_h$ and $\delta=\delta_h$. Choose $n_1$ as in \eqref{2.3}. Use Lemma~\ref{l3.1} with $m=n_1$, $\varepsilon=1/8$ and successive point masses beyond the segment. After choosing $\mathbf u_i,\mathbf v_i$, choose $n_{i+1}$ satisfying \eqref{2.3} and use point masses beyond $\supp\mathbf u_i$. Repeat up to $p$ and apply \eqref{2.7}.
\end{proof}

\section{The recursive norm}
\label{s4}

Take
\[
\Gamma=\{\mathsf{c}_i:i\ge 1\}\mathbin{\dot\cup}\{\mathsf{a}_d:d\in D\},\quad \gamma_{2i-1}=\mathsf{c}_i,\quad \gamma_{2i}=\mathsf{a}_{2^{4(i+5)}}\ (i\ge 1).
\]
Use this enumeration in Sections~\ref{s2} and~\ref{s3}. For $0\le m\le n$ let $(m,n]_\Gamma$ denote $\{\gamma_j:m<j\le n\}$. Write $Q_m=Q_{(0,m]_\Gamma}$, $Q_0=0$ and $Q_{>m}$ for restriction to $\{\gamma_j:j>m\}$. Define the weight vector $\boldsymbol r$ by $\boldsymbol r(\mathsf{c}_i)=0$, $\boldsymbol r(\mathsf{a}_d)=r_d$. Then
\begin{equation}
\label{4.1}
\|\boldsymbol r\|_1=\sum_{j\ge 6}2^{-j}=\frac{1}{32},\quad \|\boldsymbol r\|_2^2=\sum_{j\ge 6}4^{-j}=\frac{1}{3072}.
\end{equation}
We use $\N$ for the coordinates of $\frX$ and $\Gamma$ for the coordinates of the sequence of seminorms. Write $e_i$ for the $i$th unit vector on $\N$ and $e_i^*(x)=x(i)$.

\begin{definition}\label{d4.1}
Write $\Q$ for the rationals. For $h\in\N$ put
\[
\ratcoeffs_h=\{\alpha\in c_{00}(\Gamma,\Q):\|\alpha\|_2\le 1,\ |\alpha|\le 2c\ \text{for some }c\in \coeffs_h\}.
\]
\end{definition}

A group $G$ consists of a label $h$, a vector $\alpha\in \ratcoeffs_h$, and a finitely supported functional $b_\gamma$ with rational coefficients on $c_{00}(\N)$ for each $\gamma\in\supp\alpha$. Its functional is
\[
g_G=\sum_{\gamma\in\supp\alpha}\alpha(\gamma)b_\gamma\ne 0 .
\]
Write $h_G=h$, $\alpha_G=\alpha$ and $\supp G=\supp g_G$. The supports of the $b_\gamma$ may intersect. Equality of groups means equality of all the data; the vector $c$ witnessing membership in $\ratcoeffs_h$ is not part of these data.

By Proposition~\ref{p2.4} and \eqref{2.6},
\begin{equation}
\label{4.2}
\|\alpha\|_\infty\le 4p_h^{-1/2}\le 2^{-h},\quad
\langle|\alpha|,|\beta|\rangle\le 4\cdot 2^{-\min(h,h')}\quad(\alpha\in \ratcoeffs_h,\ \beta\in \ratcoeffs_{h'},\ h\ne h').
\end{equation}
Choose pairwise disjoint infinite subsets $H_d$ of $\N$ with $\min H_d\ge d$ and infinite complement $H_*$. For example, take distinct classes of a partition into infinite sets, reserve one class and remove the integers below $d$ from class $d$. The set of groups is countable. Fix an injection
\[
\sigma:\{(d,G_1,\dots,G_t):d\in D,\ t\ge 1,\ G_j\ \text{groups}\}\longrightarrow H_*
\]
such that
\begin{equation}
\label{4.3}
\sigma(d,G_1,\dots,G_t)>\max\Bigl(\{d\}\cup\{h_{G_j}:j\le t\}\cup\bigcup_{j\le t}\supp G_j\Bigr).
\end{equation}
Enumerate the domain and choose a fresh value above this finite maximum at each step.

\begin{definition}\label{d4.2}
A $d$-chain is a sequence $G_1<\cdots<G_d$ in the order of their supports on $\N$ such that
\[
h_{G_1}\in H_d,\quad h_{G_{j+1}}=\sigma(d,G_1,\dots,G_j)\quad(1\le j<d).
\]
\end{definition}

\begin{lemma}\label{l4.3}
The labels on a chain are strictly increasing and at least its length. A label occurring on any chain determines the length, its position and all the preceding groups. Two chains sharing a label have equal length, and the groups at all common labels except possibly the largest coincide.
\end{lemma}

\begin{proof}
The first assertion follows from \eqref{4.3}. A label in $H_d$ occurs only at the start of a $d$-chain; for a label in $H_*$ the assertion follows from the injectivity of $\sigma$. Apply this to the largest shared label.
\end{proof}

For a set $\mathcal G$ of rational functionals, denote by $\aco_\Q(\mathcal G)$ the set of finite sums $\sum_j t_jf_j$ with $f_j\in \mathcal G$, $t_j\in\Q$, $\sum_j|t_j|\le 1$, including $0$.

\begin{definition}\label{d4.4}
Set $\tests_d(0)=\{0\}$ for every $d\in D$. For $d^\prime\in D$ and $n\ge 0$ put
\[
\ratdual_{\mathsf{c}_i}(n)=\{te_i^*:t\in\Q,\ |t|\le 1\},\quad \ratdual_{\mathsf{a}_{d'}}(n)=\aco_\Q(\tests_{d'}(n)).
\]
Call a group available at stage $n$ if $b_\gamma\in \ratdual_\gamma(n)$ at every occupied position. Form $\tests_d(n+1)$ by adjoining to $\tests_d(n)$ all functionals
\begin{equation}
\label{4.4}
 P_I^*\!\left(r_d\sum_{j=1}^d g_{G_j}\right),
 \quad (G_j)_{j=1}^d\text{ a }d\text{-chain available at stage }n .
\end{equation}
Here $(P_I^*f)(x)=f(P_Ix)$ and $I$ is any interval of $\N$, including $\N$. Write $\tests_d=\bigcup_n \tests_d(n)$ and $\ratdual_\gamma=\bigcup_n \ratdual_\gamma(n)$. A group or chain is called admissible if it is available at some finite stage.
\end{definition}

For $x\in c_{00}(\N)$ define
\begin{equation}
\label{4.5}
\semid_d(x)=\sup_{f\in \tests_d}|f(x)|,\quad \profile(x)_{\mathsf{c}_i}=|x(i)|,\quad \profile(x)_{\mathsf{a}_d}=\semid_d(x),
\end{equation}
and
\begin{equation}
\label{4.6}
\|x\|=\|\profile(x)\|_2=\Bigl(\sum_i|x(i)|^2+\sum_{d\in D}\semid_d(x)^2\Bigr)^{1/2}.
\end{equation}
Let $\frX$ be the completion for \eqref{4.6}.

All functionals remain rational since $r_{2^{4j}}=2^{-j}$. The sets at stage $n$ increase with $n$, so a finite family of admissible groups is available at the maximum of their stages; in particular $\ratdual_{\mathsf{a}_{d'}}=\aco_\Q(\tests_{d'})$. No comparison between $d'$ and $d$ is required in \eqref{4.4}.

\begin{proposition}\label{p4.5}
Formula \eqref{4.6} defines a norm with
\begin{equation}
\label{4.7}
\|x\|_2\le\|x\|\le 2\|x\|_1\quad(x\in c_{00}(\N)).
\end{equation}
The sequence $(e_i)$ is a bimonotone Schauder basis of $\frX$. For $x,y\in \frX$, an interval $I$ and an admissible group $G$,
\begin{equation}
\label{4.8}
\profile(P_Ix)\le \profile(x),\quad \|\profile(x)-\profile(y)\|_2\le\|x-y\|,
\end{equation}
and
\begin{equation}
\label{4.9}
|g_G(P_Ix)|\le\langle|\alpha_G|,\profile(x)\rangle\le\|x\|.
\end{equation}
\end{proposition}

\begin{proof}
Let $\semid_d^{(n)}$ and $\profile^{(n)}$ denote the expressions in~\eqref{4.5} with $\tests_d(n)$ in place of $\tests_d$. Put $C_n=\sup_i\|\profile^{(n)}(e_i)\|_2$. Then $C_0=1$. For any group available at stage $n$, each $|b_\gamma(e_i)|\le \profile^{(n)}(e_i)_\gamma$, hence $|g_G(e_i)|\le C_n$. At most one group of a chain meets $\{i\}$, and earlier chains are still available, so
\[
\semid_d^{(n+1)}(e_i)\le r_dC_n,\quad C_{n+1}^2\le 1+\|\boldsymbol r\|_2^2C_n^2\le (1-\|\boldsymbol r\|_2^2)^{-1}
\]
by induction. The last bound is $3072/3071<4$. Monotone convergence of the squares gives $\|e_i\|\le 2$. Since every coordinate of $\profile$ is a seminorm, the triangle inequality in $\ell_2(\Gamma)$ gives the upper bound in \eqref{4.7}; the lower bound follows from the positions $\mathsf{c}_i$.

Since $P_J^*P_I^*=P_{I\cap J}^*$, interval restrictions preserve $\tests_d$ in \eqref{4.4}, with the empty intersection giving zero. This proves the first inequality of \eqref{4.8}. The partial sum projections are contractions and converge on the dense subspace $c_{00}(\N)$, hence on $\frX$; their complementary projections are contractions as well. The coordinatewise inequality $|\profile(x)-\profile(y)|\le \profile(x-y)$ gives the second inequality of \eqref{4.8}. For \eqref{4.9} use $|b_\gamma(P_Ix)|\le \profile(P_Ix)_\gamma$ and Cauchy--Schwarz. All these estimates extend by continuity, and the extensions of $\semid_d$ still satisfy \eqref{4.5} since $\tests_d\subseteq B_{\frX^*}$.
\end{proof}

\section{Limits of the seminorms}
\label{s5}

\begin{lemma}\label{l5.1}
Suppose $(x_i)$ is a bounded block sequence in $\frX$. If $\profile(x_i)\to\boldsymbol p$ in the norm of $\ell_2(\Gamma)$, then $\boldsymbol p=0$. If $\profile(x_i)\to\boldsymbol p$ coordinatewise and $\|x_i\|\to \Lambda>0$, then
\begin{equation}
\label{5.1}
\lim_i\|\profile(x_i)-\boldsymbol p\|_2^2=\Lambda^2-\|\boldsymbol p\|_2^2>0 .
\end{equation}
\end{lemma}

\begin{proof}
In the first assertion assume the blocks are nonzero, as is permissible unless the conclusion is immediate. Set $m_i^{\min}=\min\supp x_i$. Each $\boldsymbol p(\mathsf{c}_k)=0$. Fix $d\in D$. For a test \eqref{4.4}, omit the groups preceding the first whose support meets $\supp(P_Ix_i)$; if there is no such group the value is zero. The first group contributes at most $r_d\|x_i\|$. By \eqref{4.3} every later label exceeds $m_i^{\min}$. For $\alpha\in \ratcoeffs_h$, $h>m_i^{\min}$, and $m_*\in\N$,
\[
\langle|\alpha|,\profile(x_i)\rangle\le 2^{-m_i^{\min}}\|Q_{m_*}\boldsymbol p\|_1+\|Q_{>m_*}\boldsymbol p\|_2+\|\profile(x_i)-\boldsymbol p\|_2 .
\]
For fixed $d$, apply \eqref{4.9}, take the supremum over the tests in \eqref{4.4} and let $i\to\infty$. The first group and at most $d-1$ later terms give
\[
 \boldsymbol p(\mathsf a_d)\le r_d\|\boldsymbol p\|_2+
 r_d(d-1)\|Q_{>m_*}\boldsymbol p\|_2.
\]
Letting $m_*\to\infty$ before summing over $d$, we obtain
\[
 \|\boldsymbol p\|_2^2=\sum_{d\in D}\boldsymbol p(\mathsf a_d)^2
 \le\|\boldsymbol r\|_2^2\|\boldsymbol p\|_2^2
 =\frac1{3072}\|\boldsymbol p\|_2^2.
\]
Thus $\boldsymbol p=0$.

For the second assertion, Fatou's lemma gives $\boldsymbol p\in\ell_2(\Gamma)$. Boundedness and convergence against finitely supported vectors imply $\profile(x_i)\rightharpoonup\boldsymbol p$ in $\ell_2(\Gamma)$. Expanding the square gives the equality in \eqref{5.1}. Equality to zero would imply norm convergence and then $\Lambda=\|\boldsymbol p\|_2=0$ by the first assertion.
\end{proof}

\begin{proposition}\label{p5.2}
The basis of $\frX$ is boundedly complete.
\end{proposition}

\begin{proof}
Suppose $x^{[n]}=\sum_{i=1}^n a_ie_i$ and $\sup_n\|x^{[n]}\|<\infty$. Since $x^{[n]}=P_{[1,n]}x^{[m]}$ for $n\le m$, \eqref{4.8} implies that $\profile(x^{[n]})$ increases coordinatewise to $\boldsymbol p_\infty\in\ell_2(\Gamma)$. If $(x^{[n]})$ is not Cauchy, there are $m_1^-<m_1^+<m_2^-<m_2^+<\cdots$ such that $x_j=x^{[m_j^+]}-x^{[m_j^-]}$ satisfy $\inf_j\|x_j\|>0$. As $\profile(x_j)\le\boldsymbol p_\infty$, diagonal selection followed by dominated convergence gives a norm convergent subsequence of $\profile(x_j)$, contradicting Lemma~\ref{l5.1}.
\end{proof}

\begin{lemma}\label{l5.3}
Let $(x_i)$ be a bounded block sequence with $\profile(x_i)\to\boldsymbol p$ coordinatewise. On a subsequence there are successive finite intervals $E_i\subset\Gamma$ such that
\begin{equation}
\label{5.2}
\xi_i=Q_{E_i}\profile(x_i),\quad \|\profile(x_i)-\boldsymbol p-\xi_i\|_2\to 0 .
\end{equation}
For countably many such sequences one can use the same subsequence and intervals, with convergence for each fixed sequence.
\end{lemma}

\begin{proof}
Write $\boldsymbol p_j$ for the $j$th limit and $x_{i,j}$ for the corresponding vectors. Let $\varepsilon_t=2^{-t}$. Take $m_0$ with $\|Q_{>m_0}\boldsymbol p_1\|_2<\varepsilon_1$. At step $t$ the preceding choice gives $\|Q_{>m_{t-1}}\boldsymbol p_j\|_2<\varepsilon_t$ for $j\le t$. Choose $i_t>i_{t-1}$, starting with $i_0=0$, so that
\[
\|Q_{m_{t-1}}(\profile(x_{i_t,j})-\boldsymbol p_j)\|_2<\varepsilon_t\quad(j\le t).
\]
Choose $m_t>m_{t-1}$ with $\|Q_{>m_t}\profile(x_{i_t,j})\|_2<\varepsilon_t$ for $j\le t$ and $\|Q_{>m_t}\boldsymbol p_j\|_2<\varepsilon_{t+1}$ for $j\le t+1$. For $E_t=(m_{t-1},m_t]_\Gamma$ and $u=\profile(x_{i_t,j})$ with $j\le t$,
\[
 \|u-\boldsymbol p_j-Q_{E_t}u\|_2
 \le \|Q_{m_{t-1}}(u-\boldsymbol p_j)\|_2
    +\|Q_{>m_{t-1}}\boldsymbol p_j\|_2+\|Q_{>m_t}u\|_2
 <3\varepsilon_t.
\]
For each fixed $j$ this proves \eqref{5.2} as $t\to\infty$.
\end{proof}

\section{Finite combinations and reflexivity}
\label{s6}

\begin{lemma}\label{l6.1}
Let $(x_i)$ be a block sequence with $\|x_i\|\le B$, $B>0$. Fix $d\in D$ and $\tau>0$. On an infinite subsequence, for every nonempty finite set $F$ of retained indices and every $\boldsymbol s=\sum_{i\in F}a_ix_i$ with $\sum_{i\in F}a_i^2\le 1$,
\begin{equation}
\label{6.1}
\semid_d(\boldsymbol s)\le r_d(\|\boldsymbol s\|+B)+\max_{i\in F}\bigl(|a_i|\semid_d(x_i)\bigr)+d^{3/4}\sqrt{|F|}\,\tau .
\end{equation}
\end{lemma}

\begin{proof}
If infinitely many blocks vanish, take that subsequence. Otherwise discard the zero blocks. For each $i$ let $\mathcal U_i$ consist of labels $h$ occurring on admissible $d$-chains for which some $\alpha\in \ratcoeffs_h$ satisfies $\langle|\alpha|,\profile(x_i)\rangle>\tau$. Choose $h_0$ with $4B^2\,2^{-h_0}<\tau^2/2$. For $m$ distinct such labels $h_j\ge h_0$ choose witnesses $\alpha^{[j]}$.
By~\eqref{4.2} and Cauchy--Schwarz,
\begin{align*}
 m^2\tau^2
 &<\Bigl\langle\sum_{j=1}^m|\alpha^{[j]}|,\profile(x_i)\Bigr\rangle^2
 \le B^2\Bigl\|\sum_{j=1}^m|\alpha^{[j]}|\Bigr\|_2^2\\
 &\le B^2\bigl(m+4m(m-1)2^{-h_0}\bigr)
 \le B^2m+\tfrac12 m^2\tau^2 .
\end{align*}
Hence $m<2B^2/\tau^2$ and $|\mathcal U_i|\le h_0+2B^2/\tau^2$.
For each $h\in \mathcal U_i$ adjoin all labels preceding it on its unique path from Lemma~\ref{l4.3}. The resulting sets $\mathcal T_i$ satisfy $|\mathcal T_i|\le d|\mathcal U_i|$.

Pass to an infinite subsequence on which $\mathcal T_i\cap \mathcal T_j=\mathcal R$ for $i\ne j$, with $\mathcal R$ fixed and finite. To see this, induct on the cardinality bound. If every element occurs finitely often, select pairwise disjoint sets recursively. Otherwise retain the sets containing one element of infinite multiplicity, delete it, apply induction and restore it. Pass to a tail with $\min\supp x_i>\max(\mathcal R\cup\{0\})$.

Fix $f=r_d\sum_{t=1}^d g_t\circ P_I$ as in~\eqref{4.4}, where $g_t=g_{G_t}$ and $h_t=h_{G_t}$. Let $t_0$ be the first index for which $\supp G_{t_0}$ meets $\bigcup_{i\in F}\supp(P_Ix_i)$. If none exists, $f(\boldsymbol s)=0$ and the bound is immediate. Otherwise~\eqref{4.3} gives $h_t>\max(\mathcal R\cup\{0\})$ for $t>t_0$. Put
\[
 F_*=\{i\in F: |g_t(P_Ix_i)|>\tau\ \text{for some }t>t_0\}.
\]
If $i\ne j$ in $F_*$ have witnesses $t\le t'$, then $h_t\in \mathcal U_i$ and $h_{t'}\in \mathcal U_j$ by~\eqref{4.9}. Since $h_t$ equals or precedes $h_{t'}$ on this chain, $h_t\in \mathcal T_i\cap \mathcal T_j=\mathcal R$, a contradiction. Hence $|F_*|\le1$.

If $F_*=\{i_*\}$, all terms before $t_0$ vanish on $x_{i_*}$. Keeping the signs in the sum, we obtain
\[
 \left|r_d\sum_{t>t_0}g_t(P_Ix_{i_*})\right|
 =\left|f(x_{i_*})-r_dg_{t_0}(P_Ix_{i_*})\right|
 \le \semid_d(x_{i_*})+r_d B .
\]
Applying~\eqref{4.9} to the first term and using $\sum_{i\in F}a_i^2\le1$, we get
\begin{align*}
 |f(\boldsymbol s)|
 &\le r_d|g_{t_0}(P_I\boldsymbol s)|
   +\sum_{i\in F_*}|a_i|\bigl(\semid_d(x_i)+r_dB\bigr)
   +r_d d\tau\sum_{i\in F\setminus F_*}|a_i|\\
 &\le r_d(\|\boldsymbol s\|+B)+\max_{i\in F}\bigl(|a_i|\semid_d(x_i)\bigr)
   +d^{3/4}\sqrt{|F|}\,\tau .
\end{align*}
The middle sum in the first line is zero if $F_*=\emptyset$. Taking the supremum over $f$ proves~\eqref{6.1}.
\end{proof}

\begin{proposition}\label{p6.2}
Let $(x_i)$ be a block sequence with $\|x_i\|\le B$, $B>0$. Suppose $\profile(x_i)\to\boldsymbol p$ coordinatewise and \eqref{5.2} holds with successive $E_i$. For every $k\in\N$ and $\varepsilon>0$ there exists an infinite subsequence such that for every nonempty finite subset $F$ of its indices, $|F|\le k$, and $\sum_{i\in F}a_i^2\le 1$, the vector $\boldsymbol s=\sum_{i\in F}a_ix_i$ satisfies
\begin{equation}
\label{6.2}
\profile(\boldsymbol s)\le\sum_{i\in F}|a_i|\xi_i+\|a\|_\infty\boldsymbol p+(\|\boldsymbol s\|+B)\boldsymbol r+\boldsymbol\epsilon,\quad \boldsymbol\epsilon\ge 0,\quad \|\boldsymbol\epsilon\|_2\le\varepsilon .
\end{equation}
Here $\boldsymbol\epsilon$ may depend on $F$ and $a$, but the subsequence depends only on $k$ and $\varepsilon$ for the given data. If $\varepsilon\le B/4$, then
\begin{equation}
\label{6.3}
\|\boldsymbol s\|\le 3B.
\end{equation}
\end{proposition}

\begin{proof}
Choose $0<\varepsilon_0<\varepsilon/(2k+2)$ and put
\[
\boldsymbol\delta_i=|\profile(x_i)-\boldsymbol p-\xi_i|,\quad \boldsymbol\tau(\gamma_j)=\varepsilon_0\,2^{-j}.
\]
Pass to a tail with $\|\boldsymbol\delta_i\|_2<\varepsilon_0$ and choose $m^\circ_0$ with $\|Q_{>m^\circ_0}\boldsymbol p\|_2<\varepsilon_0$. Omit any $E_i$ meeting the first $m^\circ_0$ positions. For a finite cut $m^\circ$ perform the following thinning. For every $\gamma_j=\mathsf{a}_d$ with $j\le m^\circ$ use Lemma~\ref{l6.1} in succession with $\tau=\boldsymbol\tau(\gamma_j)/(d^{3/4}\sqrt k)$. The resulting infinite sequence satisfies \eqref{6.1} at all these positions with last term at most $\boldsymbol\tau(\gamma_j)$ whenever $|F|\le k$; the bounds persist on subsequences.

First thin at $m^\circ_0$. At step $n$ select an index $i_n$ from the remaining sequence, with $E_{i_n}$ beyond $m^\circ_{n-1}$. Choose $m^\circ_n>m^\circ_{n-1}$ so that $E_{i_n}\subseteq(m^\circ_{n-1},m^\circ_n]_\Gamma$ and $\|Q_{>m^\circ_n}\profile(x_{i_n})\|_2<\varepsilon_0$. Thin the remaining tail at $m^\circ_n$. All subsequent indices belong to this thinned tail.

Fix $F$ and extend the coefficient family $a$ by zero off $F$. Write $m_{i_n}=m^\circ_n$ for $i_n\in F$ and set
\begin{equation}
\label{6.4}
\boldsymbol\epsilon=\sum_{i\in F}|a_i|Q_{>m_i}\profile(x_i)+Q_{>m^\circ_0}\boldsymbol p+\sum_{i\in F}\boldsymbol\delta_i+\boldsymbol\tau .
\end{equation}
On the chosen subsequence, for every such $F$ and $a$ we have
\[
 \|\boldsymbol\epsilon\|_2\le\varepsilon_0\sum_{i\in F}|a_i|+\varepsilon_0+|F|\varepsilon_0+\|\boldsymbol\tau\|_2
 \le(2k+2)\varepsilon_0<\varepsilon .
\]
Put $k_F=|F|$, list $F=\{j_1<\cdots<j_{k_F}\}$ and set $m^F_0=m^\circ_0$, $m^F_\ell=m_{j_\ell}$ for $1\le\ell\le k_F$.

At an ordinary position $\mathsf{c}_j$ at most one block is nonzero, so
\[
|\boldsymbol s(j)|\le\Bigl(\sum_{i\in F}|a_i|\xi_i+\|a\|_\infty\boldsymbol p+\sum_{i\in F}\boldsymbol\delta_i\Bigr)(\mathsf{c}_j).
\]
At a chain position in the first $m^\circ_0$ coordinates use \eqref{6.1} on the entire sum; all $\xi_i$ vanish there, so the maximum is bounded by $\|a\|_\infty\boldsymbol p+\sum_{i\in F}\boldsymbol\delta_i$.

Suppose $\gamma=\gamma_j=\mathsf a_d\in(m^F_{\ell-1},m^F_\ell]_\Gamma$ and put $i=j_\ell$. Write $\boldsymbol s=\boldsymbol s^-+a_ix_i+\boldsymbol s^+$ in increasing order. The first two parts satisfy
\begin{align*}
 \semid_d(\boldsymbol s^-)
 &\le\sum_{\substack{u\in F\\u<i}}|a_u|\,\bigl(Q_{>m_u}\profile(x_u)\bigr)_\gamma,\\
 |a_i|\semid_d(x_i)
 &\le |a_i|\xi_i(\gamma)
   +\bigl(Q_{>m^\circ_0}\boldsymbol p\bigr)_\gamma+\boldsymbol\delta_i(\gamma).
\end{align*}
Indeed, $m_u<j$ for $u<i$ in $F$, and $|a_i|\boldsymbol p(\gamma)\le (Q_{>m^\circ_0}\boldsymbol p)_\gamma$ since $j>m^\circ_0$. The remaining sum $\boldsymbol s^+$ is an interval projection of $\boldsymbol s$. For $u\in F$ with $u>i$ we have $\xi_u(\gamma)=0$ since $j\le m_i$. Thinning at $m_i$ and applying \eqref{6.1} to $\boldsymbol s^+$ therefore gives
\[
 \semid_d(\boldsymbol s^+)
 \le r_d(\|\boldsymbol s\|+B)+\|a\|_\infty\boldsymbol p(\gamma)
 +\sum_{\substack{u\in F\\u>i}}\boldsymbol\delta_u(\gamma)+\boldsymbol\tau(\gamma).
\]
This holds trivially if the remaining sum is empty. Adding the three inequalities counts each $\boldsymbol\delta_u$ at most once. Beyond $m^F_{k_F}$ the first term of \eqref{6.4} covers all blocks. This proves \eqref{6.2}.
Finally assume $\varepsilon\le B/4$. We have $\|\boldsymbol p\|_2\le B$ by Fatou's lemma and $\|\sum_i|a_i|\xi_i\|_2^2=\sum_i a_i^2\|\xi_i\|_2^2\le B^2$. Taking norms in \eqref{6.2} and using \eqref{4.1} yields
\[
\|\boldsymbol s\|\le 2B+\frac{\|\boldsymbol s\|+B}{32}+\varepsilon
 \quad\Longrightarrow\quad
 \frac{31}{32}\|\boldsymbol s\|\le\frac{73}{32}B,
\]
so $\|\boldsymbol s\|\le(73/31)B<3B$, as asserted in~\eqref{6.3}.
\end{proof}

\begin{corollary}\label{c6.3}
The basis of $\frX$ is shrinking and $\frX$ is reflexive.
\end{corollary}

\begin{proof}
If $\|f-P_{[1,n]}^*f\|$ does not tend to zero for some $f\in B_{\frX^*}$, the restriction norms of $f$ on the tail spaces have a positive limit, since the tail projections are contractive. Approximating by finitely supported vectors and choosing signs gives a normalized block sequence $(x_i)$ with $f(x_i)>\eta_0>0$. Take a coordinatewise convergent subsequence of $\profile(x_i)$, then apply Lemma~\ref{l5.3}. Choose $k>(3/\eta_0)^2$ and use Proposition~\ref{p6.2} with $B=1$, $\varepsilon=1/4$. For any $k$ retained terms,
\[
3\ge\Bigl\|k^{-1/2}\sum_{i\in F}x_i\Bigr\|\ge k^{-1/2}\sum_{i\in F}f(x_i)>\sqrt{k}\,\eta_0>3,
\]
a contradiction. Thus the linear span of $(e_i^*)$ is dense in $\frX^*$.

For $x^{**}\in \frX^{**}$ put $x^{[n]}=\sum_{i=1}^n x^{**}(e_i^*)e_i$. For $f\in B_{\frX^*}$, $|f(x^{[n]})|=|x^{**}(P_{[1,n]}^*f)|\le\|x^{**}\|$. By Proposition~\ref{p5.2}, $x^{[n]}\to x\in \frX$. Density gives $x^{**}(f)=f(x)$ for every $f\in \frX^*$, which proves reflexivity.
\end{proof}

\begin{proposition}\label{p6.4}
Let $\frE$ be a real Banach space with a Schauder basis. Suppose positive integers $\widetilde{k}_j\to\infty$ and constants $c_j\to\infty$ are such that, for every successive family $\widetilde{z}_1<\cdots<\widetilde{z}_{\widetilde{k}_j}$ in $\frE$ with $\|\widetilde{z}_i\|_{\frE}\ge 1$,
\begin{equation}
\label{6.5}
\Bigl\|(\widetilde{k}_j)^{-1/2}\sum_{i=1}^{\widetilde{k}_j}\widetilde{z}_i\Bigr\|_{\frE}\ge c_j .
\end{equation}
Then $\ops(\frX,\frE)=\cpt(\frX,\frE)$.
\end{proposition}

\begin{proof}
If $A\in \ops(\frX,\frE)$ is noncompact, its restriction norms on the tail spaces do not tend to zero; otherwise $AP_{[1,n]}\to A$ in norm since $\|I_{\frX}-P_{[1,n]}\|\le 1$. Thus there are normalized successive blocks $x_i$ and $c_*>0$ with $\|Ax_i\|_{\frE}\ge 2c_*$. By Corollary~\ref{c6.3} the $x_i$, and hence the $Ax_i$, are weakly null. For a fixed initial projection in $\frE$, the images of $Ax_i$ converge to zero in norm, and each $Ax_i$ has arbitrarily small tails. Bounding these two errors successively by $c_*2^{-i-2}$, pass to a subsequence and choose successive blocks $\widetilde{z}_i$ of $\frE$ with $\sum_i\|Ax_i-\widetilde{z}_i\|_{\frE}<c_*$, so that $\|\widetilde{z}_i\|_{\frE}\ge c_*$.

Take a coordinatewise convergent subsequence of $\profile(x_i)$ and apply Lemma~\ref{l5.3}. For each fixed $j$, Proposition~\ref{p6.2} with $k=\widetilde{k}_j$, $B=1$, $\varepsilon=1/4$ gives a set $F$ of $\widetilde{k}_j$ indices for which
\[
c_*c_j-c_*\le\Bigl\|A\Bigl((\widetilde{k}_j)^{-1/2}\sum_{i\in F}x_i\Bigr)\Bigr\|_{\frE}\le 3\|A\|,
\]
by applying \eqref{6.5} to $(\widetilde{z}_i/c_*)_{i\in F}$. Letting $j\to\infty$ gives a contradiction.
\end{proof}

\Needspace{7\baselineskip}
\begin{corollary}\label{c6.5}
Let $\frE$ be a real Banach space with a Schauder basis. Suppose $\mathcal W\subset B_{\frE^*}$ is symmetric, is closed under interval restriction and satisfies $\|z\|_{\frE}=\sup_{f\in \mathcal W}|f(z)|$ for every $z\in \frE$. Suppose also that for positive integers $\widetilde{k}_j\to\infty$ and weights $\vartheta_j>0$,
\[
f_1<\cdots<f_{\widetilde{k}_j},\quad f_i\in \mathcal W\ \Longrightarrow\ \vartheta_j\sum_{i=1}^{\widetilde{k}_j}f_i\in \mathcal W .
\]
If $\vartheta_j\sqrt{\widetilde{k}_j}\to\infty$, then every bounded operator $\frX\to \frE$ is compact.
\end{corollary}

\begin{proof}
Given $0<\varepsilon<1$ and blocks as in~\eqref{6.5}, symmetry and interval restriction give $f_i\in \mathcal W$ supported on the interval hull of $\supp \widetilde{z}_i$ with $f_i(\widetilde{z}_i)>1-\varepsilon$. Hence
\[
 \left\|(\widetilde{k}_j)^{-1/2}\sum_{i=1}^{\widetilde{k}_j}\widetilde{z}_i\right\|_{\frE}
 \ge\frac{\vartheta_j}{\sqrt{\widetilde{k}_j}}\sum_{i=1}^{\widetilde{k}_j}f_i(\widetilde{z}_i)
 >(1-\varepsilon)\vartheta_j\sqrt{\widetilde{k}_j}.
\]
Let $\varepsilon\downarrow0$ and apply Proposition~\ref{p6.4} with $c_j=\vartheta_j\sqrt{\widetilde{k}_j}$.
\end{proof}

\section{Separation on successive intervals of \texorpdfstring{$\Gamma$}{Gamma}}
\label{s7}

Fix block pairs as in \eqref{1.2}, supported on successive finite intervals $I_i\subset\N$, and retain the notation after passing to subsequences.

\begin{lemma}\label{l7.1}
On a subsequence there are $\boldsymbol p\in\ell_2(\Gamma)$, successive finite intervals $E_i\subset\Gamma$ and a constant $b>0$ such that \eqref{5.2} holds for $x_i$ and
\begin{equation}
\label{7.1}
\|Q_{E_i}\profile(sx_i+ty_i)\|_2\ge 4b\sqrt{s^2+t^2}\quad(s,t\in\R,\ i\in\N).
\end{equation}
\end{lemma}

\begin{proof}
Let $\Theta=\{(s,t)\in\R^2:s^2+t^2=1\}$ and $w_i(\theta)=sx_i+ty_i$ for $\theta=(s,t)\in\Theta$. By \eqref{1.2},
\[
|t|\eta\le\|w_i(\theta)\|,\quad |s|\le\|w_i(\theta)\|+B|t|.
\]
Thus on $\Theta$,
\[
\bigl(1+(B+1)/\eta\bigr)^{-1}\le\|w_i(\theta)\|\le 1+B .
\]
By~\eqref{4.8}, $\theta\mapsto\|w_i(\theta)\|$ and $\theta\mapsto\profile(w_i(\theta))$ are $(1+B)$-Lipschitz. Choose a countable dense set $\Theta_0\subset \Theta$ containing $(1,0)$. By a diagonal subsequence, for each $\theta\in \Theta_0$,
\[
\|w_i(\theta)\|\to \Lambda_\theta,\quad \profile(w_i(\theta))\to\boldsymbol p_\theta\ \text{coordinatewise}.
\]
Fatou's lemma applied to the squared differences gives $\|\boldsymbol p_\theta-\boldsymbol p_{\theta'}\|_2\le(1+B)\|\theta-\theta'\|_2$. Both limits extend continuously to $\Theta$. By density and the Lipschitz bounds, both convergences hold throughout $\Theta$.

For every $\theta\in\Theta$, the sequence $(w_i(\theta))$ is a bounded block sequence with $\Lambda_\theta\ge (1+(B+1)/\eta)^{-1}>0$. By \eqref{5.1} the continuous function
\[
 \psi(\theta):=\bigl(\Lambda_\theta^2-\|\boldsymbol p_\theta\|_2^2\bigr)^{1/2}
 =\lim_i\|\profile(w_i(\theta))-\boldsymbol p_\theta\|_2
\]
is positive on all of $\Theta$. Hence $b:=\tfrac18\min_{\theta\in\Theta}\psi(\theta)>0$.

Apply Lemma~\ref{l5.3} simultaneously to the countable family indexed by $\Theta_0$. For $\psi_i(\theta)=\|Q_{E_i}\profile(w_i(\theta))\|_2$ and each $\theta\in\Theta_0$, \eqref{5.2} gives
\[
 \bigl|\psi_i(\theta)-\|\profile(w_i(\theta))-\boldsymbol p_\theta\|_2\bigr|
 \le\|\profile(w_i(\theta))-\boldsymbol p_\theta-Q_{E_i}\profile(w_i(\theta))\|_2\longrightarrow0.
\]
For any finite $\varepsilon$-net $\Theta_\varepsilon\subseteq\Theta_0$ of $\Theta$,
\[
 \sup_{\Theta}|\psi_i-\psi|\le\max_{\Theta_\varepsilon}|\psi_i-\psi|+(1+B)\varepsilon
 +\sup_{\substack{\theta,\theta'\in\Theta\\ \|\theta-\theta'\|_2\le\varepsilon}}|\psi(\theta)-\psi(\theta')|.
\]
Let $i\to\infty$, then $\varepsilon\downarrow0$. Uniform continuity of $\psi$ yields $\psi_i\to\psi$ uniformly. Thus $\psi_i\ge4b$ on a tail, giving~\eqref{7.1} by homogeneity. Direction $(1,0)\in\Theta_0$ gives \eqref{5.2} for $x_i$ with $\boldsymbol p=\boldsymbol p_{(1,0)}$.
\end{proof}

For finite intervals $I\subset\N$, $E\subset\Gamma$ write $\frX_I=P_I\frX$ and $q_E(x)=\|Q_E\profile(x)\|_2$. For $\gamma\in E$ let
\[
\dualhull_{\gamma,I}=\overline{\aco}\{f\!\upharpoonright_{\frX_I}:f\in \ratdual_\gamma\}\subseteq \frX_I^*,
\]
where $\overline{\aco}$ denotes the closed real absolutely convex hull. We extend members of $\frX_I^*$ by $P_I$.

\begin{lemma}\label{l7.2}
The set of $f\in \frX_I^*$ satisfying $|f(x)|\le q_E(x)$ for every $x\in \frX_I$ equals
\begin{equation}
\label{7.2}
\Bigl\{\sum_{\gamma\in E}\alpha(\gamma)f_\gamma:\alpha\in[0,\infty)^E,\ \|\alpha\|_2\le 1,\ f_\gamma\in \dualhull_{\gamma,I}\Bigr\}.
\end{equation}
Every $f_\gamma\in \dualhull_{\gamma,I}$ can be approximated in norm by members of $\ratdual_\gamma$ supported on $I$.
\end{lemma}

\begin{proof}
Each $\dualhull_{\gamma,I}$ is compact by finite dimensionality and \eqref{4.5}. Taking the closed absolutely convex hull preserves the supremum of absolute evaluations. Since $\ratdual_{\mathsf a_d}=\aco_\Q(\tests_d)$, for $x\in\frX_I$ we have
\[
 \sup_{f\in\dualhull_{\gamma,I}}|f(x)|
 =\sup_{f\in\ratdual_\gamma}|f(x)|
 =\begin{cases}
    |x(j)|,&\gamma=\mathsf c_j,\\
    \semid_d(x),&\gamma=\mathsf a_d
  \end{cases}
 =\profile(x)_\gamma.
\]
The set in \eqref{7.2} is compact and symmetric. For two such representations and $0\le t\le 1$, put $\beta=t\alpha+(1-t)\alpha'$; at positions with $\beta(\gamma)>0$ use
\[
\frac{t\alpha(\gamma)f_\gamma+(1-t)\alpha'(\gamma)f'_\gamma}{\beta(\gamma)}\in \dualhull_{\gamma,I},
\]
and use zero elsewhere, so the set is convex. Its support function is
\[
\sup_{\alpha\ge 0,\ \|\alpha\|_2\le 1}\langle\alpha,Q_E\profile(x)\rangle=q_E(x),
\]
and finite-dimensional separation proves the equality even if $q_E$ has a nonzero kernel.

For $\gamma=\mathsf{c}_j$ the approximation follows by rational scalar approximation, taking $0$ if $j\notin I$. For $\gamma=\mathsf{a}_d$, interval restriction preserves $\tests_d$; in a finite real absolutely convex combination of restricted functionals, approximate the coefficients by rationals of no greater modulus and pass to a limit. Extension by $P_I$ is isometric since $P_I$ is contractive. Moreover, for $f\in\dualhull_{\gamma,I}$ and $x\in\frX$,
\[
 |f(P_Ix)|\le\profile(P_Ix)_\gamma\le\profile(x)_\gamma.\qedhere
\]
\end{proof}

\begin{corollary}\label{c7.3}
There exist functionals $\phi_i$ supported on $I_i$ with
\begin{equation}
\label{7.3}
\phi_i(x_i)=0,\quad \phi_i(y_i)\ge 4b,
\end{equation}
\begin{equation}
\label{7.4}
\phi_i=\sum_{\gamma\in E_i}\alpha_i(\gamma)f_{i,\gamma},\quad 0\le\alpha_i,\quad \supp\alpha_i\subseteq E_i,\quad \|\alpha_i\|_2\le 1,\quad f_{i,\gamma}\in \dualhull_{\gamma,I_i}.
\end{equation}
\end{corollary}

\begin{proof}
On $\spann\{x_i,y_i\}$ define $sx_i+ty_i\mapsto 4bt$. This is well defined by \eqref{1.2} and dominated in modulus by $q_{E_i}$ by \eqref{7.1}. Extend to $\frX_{I_i}$ by Hahn--Banach and use Lemma~\ref{l7.2}, then extend to $\frX$ by $P_{I_i}$.
\end{proof}

\section{Averages for a prescribed label}
\label{s8}

Fix $\boldsymbol p$, $E_i$, $b$, $\phi_i$ as in Lemma~\ref{l7.1} and Corollary~\ref{c7.3}. Write
\begin{equation}
\label{8.1}
\xi_i=Q_{E_i}\profile(x_i),\quad \mu_i=\frac{\xi_i^2+\alpha_i^2}{\|\xi_i\|_2^2+\|\alpha_i\|_2^2}.
\end{equation}
By \eqref{7.1} and \eqref{7.4},
\[
 0<16b^2\le\|\xi_i\|_2^2+\|\alpha_i\|_2^2\le2,
 \quad \xi_i^2+\alpha_i^2\le 2\mu_i.
\]
Thus the $\mu_i$ are successive probability vectors supported on the $E_i$.

\begin{lemma}\label{l8.1}
Fix $h$, put $q=p_h$ and let $0<\varepsilon_*<1/8$. In every tail there are finitely supported coefficients $a_i\ge 0$ with $\sum_i a_i^2=1$ and $c\in \coeffs_h$ such that, for
\[
z=\sum_i a_ix_i,\quad \widehat z=\sum_i a_iy_i,\quad \bar\alpha=\sum_i a_i\alpha_i,
\]
one has $\|z\|\le 9$, $\|\bar\alpha\|_2\le 1$ and there exist $\boldsymbol\Delta,\boldsymbol\Delta'\in\ell_2(\Gamma)$ satisfying
\begin{equation}
\label{8.2}
\profile(z)\le\sqrt2\,c+12\boldsymbol r+\boldsymbol\Delta,\quad \bar\alpha\le\sqrt2\,c+\boldsymbol\Delta',
\end{equation}
and
\begin{equation}
\label{8.3}
\boldsymbol\Delta,\boldsymbol\Delta'\ge 0,\quad \|\boldsymbol\Delta'\|_2\le 2\varepsilon_*,\quad \|\boldsymbol\Delta\|_2+\|\boldsymbol\Delta'\|_2\le 8\varepsilon_*+3/\sqrt q .
\end{equation}
\end{lemma}

\begin{proof}
\emph{First selection.} In the given tail construct successive finite index sets $(\mathcal I_\ell)_{\ell\ge1}$. At step $\ell$ take $n_\ell$ with
\begin{equation}
\label{8.4}
n_\ell^{-1/2}<\varepsilon_*,\quad n_\ell\ge 10\delta_h^{-2}M(q/\delta_h),\quad \delta_h\sqrt{\vp(n_\ell)}\ge\max_{j<\ell}|\supp \mathbf u_j|,
\end{equation}
where $\max\emptyset=0$ and the $\mathbf u_j$ have already been chosen. Put $L_\ell=L(n_\ell,\delta_h,\varepsilon_*^2)$ as in Lemma~\ref{l3.1}. Apply Proposition~\ref{p6.2} on the remaining tail with $k=L_\ell$, $B=1$ and $\varepsilon=\varepsilon_*$. Apply Lemma~\ref{l3.1} to the first $L_\ell$ retained $\mu_i$. Let $\mathcal I_\ell$ consist of the original indices of the selected terms. Set
\[
k_\ell=|\mathcal I_\ell|\ge n_\ell,\quad z_\ell^{(1)}=k_\ell^{-1/2}\sum_{i\in \mathcal I_\ell}x_i,\quad \nu_\ell=k_\ell^{-1}\sum_{i\in \mathcal I_\ell}\mu_i .
\]
The lemma gives a positive $(n_\ell,\delta_h)$-average $\mathbf u_\ell$ and $0\le \mathbf v_\ell\in B_{\frS^*}$ with
\begin{equation}
\label{8.5}
\supp \mathbf v_\ell\subseteq\supp \mathbf u_\ell\subseteq\bigcup_{i\in \mathcal I_\ell}E_i,\quad \|\mathbf u_\ell\odot \mathbf v_\ell-\nu_\ell\|_1<\varepsilon_*^2,\quad \mathbf v_\ell(\mathbf u_\ell)>1-\varepsilon_*^2 .
\end{equation}
Continue beyond the last index used. We fixed $L_\ell$ before thinning. As $k_\ell\le L_\ell$, \eqref{6.2} and~\eqref{6.3} give
\begin{equation}
\label{8.6}
\|z_\ell^{(1)}\|\le 3,\quad \profile(z_\ell^{(1)})\le \bar\xi_\ell+4\boldsymbol r+\boldsymbol\epsilon_\ell,\quad \bar\xi_\ell=k_\ell^{-1/2}\sum_{i\in \mathcal I_\ell}\xi_i,
\end{equation}
where $\boldsymbol\epsilon_\ell\ge 0$ and $\|\boldsymbol\epsilon_\ell\|_2\le 2\varepsilon_*$; the term $k_\ell^{-1/2}\boldsymbol p$ has norm at most $\varepsilon_*$.

\emph{Second selection.} Pass to a subsequence with $\profile(z_\ell^{(1)})\to\boldsymbol p'$ coordinatewise. By Lemma~\ref{l5.3} use successive finite intervals $E'_\ell\subset\Gamma$ with $\xi_\ell'=Q_{E'_\ell}\profile(z_\ell^{(1)})$ and $\|\profile(z_\ell^{(1)})-\boldsymbol p'-\xi_\ell'\|_2\to 0$. After omitting finitely many terms $\|4Q_{E'_\ell}\boldsymbol r\|_2<\varepsilon_*$. Thus
\begin{equation}
\label{8.7}
\xi_\ell'\le \bar\xi_\ell+\boldsymbol\Delta_\ell,\quad \boldsymbol\Delta_\ell=Q_{E'_\ell}(4\boldsymbol r+\boldsymbol\epsilon_\ell),\quad \|\boldsymbol\Delta_\ell\|_2\le 3\varepsilon_* .
\end{equation}
This uses $Q_{E'_\ell}\bar\xi_\ell\le \bar\xi_\ell$ and does not require $\bigcup_{i\in \mathcal I_\ell}E_i\subseteq E'_\ell$.

Apply Proposition~\ref{p6.2} to the sequence $z_\ell^{(1)}$ with $k=q$, $B=3$ and $\varepsilon=\varepsilon_*$. Choose $q$ retained indices forming $F$ and put
\[
z=q^{-1/2}\sum_{\ell\in F}z_\ell^{(1)},\quad a_i=(qk_\ell)^{-1/2},\quad \text{for }i\in \mathcal I_\ell,\ \ell\in F,
\]
with $a_i=0$ otherwise. Then $\sum_i a_i^2=\sum_{\ell\in F}k_\ell/(qk_\ell)=1$ and $\|z\|\le9$. Let $\boldsymbol\epsilon'$ be the error in~\eqref{6.2} for this second selection. Since $\supp\boldsymbol\Delta_\ell\subseteq E'_\ell$ and the $E'_\ell$ are disjoint,
\[
 \boldsymbol\Delta_0
  =\boldsymbol\epsilon'+\frac1{\sqrt q}\boldsymbol p'
       +\frac1{\sqrt q}\sum_{\ell\in F}\boldsymbol\Delta_\ell,\text{ and }
 \|\boldsymbol\Delta_0\|_2
   \le\varepsilon_*+\frac3{\sqrt q}
       +\left(\frac1q\sum_{\ell\in F}\|\boldsymbol\Delta_\ell\|_2^2\right)^{1/2}
    \le4\varepsilon_*+\frac3{\sqrt q}.
\]
Here $\|\boldsymbol p'\|_2\le3$ by Fatou's lemma. Substitution of~\eqref{8.7} into~\eqref{6.2} gives
\begin{equation}
\label{8.8}
\profile(z)\le\sum_i a_i\xi_i+12\boldsymbol r+\boldsymbol\Delta_0,\quad \boldsymbol\Delta_0\ge 0,\quad \|\boldsymbol\Delta_0\|_2\le 4\varepsilon_*+3/\sqrt q .
\end{equation}

\emph{Normalization.} List $F=\{j_1<\cdots<j_q\}$. By~\eqref{8.4}, $n_{j_1}\ge10\delta_h^{-2}M(q/\delta_h)$ and $\delta_h\sqrt{\vp(n_{j_s})}\ge|\supp \mathbf u_{j_{s-1}}|$ for $2\le s\le q$. Thus $(\mathbf u_{j_s})_{s=1}^q$ satisfies~\eqref{2.3} even after the second selection. Set
\[
\nu=\frac1q\sum_{\ell\in F}\nu_\ell=\sum_i a_i^2\mu_i,\quad
\omega=\frac1q\sum_{\ell\in F}\mathbf u_\ell\odot \mathbf v_\ell,\quad
c=\Bigl(\frac{\omega}{\|\omega\|_1}\Bigr)^{1/2}.
\]
By \eqref{8.5}, $c\in \coeffs_h$, $\|\omega-\nu\|_1<\varepsilon_*^2$ and $|1-\|\omega\|_1|<\varepsilon_*^2$, so
\[
\|\sqrt\nu-c\|_2^2\le\|\nu-c^2\|_1\le\|\nu-\omega\|_1+|1-\|\omega\|_1|<2\varepsilon_*^2 .
\]
Disjointness of the $E_i$ gives $\|\bar\alpha\|_2^2=\sum_i a_i^2\|\alpha_i\|_2^2\le 1$ and
\[
\Bigl(\sum_i a_i\xi_i\Bigr)^2=\sum_i a_i^2\xi_i^2\le 2\nu,\quad \bar\alpha^2=\sum_i a_i^2\alpha_i^2\le 2\nu .
\]
Take $\boldsymbol\Delta'=\sqrt2(\sqrt\nu-c)_+$ and $\boldsymbol\Delta=\boldsymbol\Delta_0+\boldsymbol\Delta'$. Then $\|\boldsymbol\Delta'\|_2\le2\varepsilon_*$ and
$\|\boldsymbol\Delta\|_2+\|\boldsymbol\Delta'\|_2\le\|\boldsymbol\Delta_0\|_2+2\|\boldsymbol\Delta'\|_2\le8\varepsilon_*+3/\sqrt q$.
As $\sqrt{2\nu}\le\sqrt2\,c+\boldsymbol\Delta'$, \eqref{8.8} gives~\eqref{8.2} and the bounds in~\eqref{8.3} follow.
\end{proof}

\begin{proposition}\label{p8.2}
For $h\in\N$, $\zeta>0$ and $0<\varepsilon<1/8$, every tail admits data as in Lemma~\ref{l8.1} with tolerance $\varepsilon$ and an admissible group $G$ of label $h$ supported in the interval hull $J$ of $\bigcup_{a_i>0}I_i$, with
\begin{equation}
\label{8.9}
\|z\|\le 9,\quad |g_G(z)|<\zeta,\quad g_G(\widehat z)>2b .
\end{equation}
For every admissible group $G'$ of label $h'\ne h$ and every interval $I$,
\begin{equation}
\label{8.10}
|g_{G'}(P_Iz)|\le 5\cdot 2^{-\min(h,h')}.
\end{equation}
\end{proposition}

\begin{proof}
By \eqref{2.6}, $3/\sqrt{p_h}<2^{-h}$. Choose $0<\varepsilon_*<\varepsilon$ such that
\[
 8\varepsilon_*+3/\sqrt{p_h}<2^{-h},\quad
 2\varepsilon_*<\zeta/2,\quad 2B\varepsilon_*<b .
\]
Apply Lemma~\ref{l8.1} at $\varepsilon_*$. The bounds in \eqref{8.3} then hold at $\varepsilon$ as well. Since the $I_i$ are disjoint, $\Phi=\sum_i a_i\phi_i$ satisfies
\[
\Phi(z)=\sum_i a_i^2\phi_i(x_i)=0,\quad
\Phi(\widehat z)=\sum_i a_i^2\phi_i(y_i)\ge 4b .
\]
On the finite set $E=\bigcup_{a_i>0}E_i$ write $f_\gamma=f_{i,\gamma}$ for $\gamma\in E_i$, so that $\Phi=\sum_{\gamma\in E}\bar\alpha(\gamma)f_\gamma$. Replace $\bar\alpha$ by $\widetilde\alpha=\min(\bar\alpha,2c)$. The difference $\alpha_{\rm exc}=(\bar\alpha-2c)_+$ satisfies $0\le\alpha_{\rm exc}\le\boldsymbol\Delta'$ by \eqref{8.2}. Writing $\widetilde\Phi=\sum_{\gamma\in E}\widetilde\alpha(\gamma)f_\gamma$ and using the support in $I_i$,
\begin{align*}
 |(\Phi-\widetilde\Phi)(\widehat z)|
 &\le\sum_{a_i>0} a_i\sum_{\gamma\in E_i}\alpha_{\rm exc}(\gamma)|f_{i,\gamma}(y_i)|\\
 &\le\sum_{a_i>0}a_i\|Q_{E_i}\alpha_{\rm exc}\|_2\,\|Q_{E_i}\profile(y_i)\|_2\\
 &\le B\sum_{a_i>0}a_i\|Q_{E_i}\alpha_{\rm exc}\|_2
 \le B\|\alpha_{\rm exc}\|_2\le 2B\varepsilon_* .
\end{align*}
The same calculation with $x_i$ in place of $y_i$ gives $|(\Phi-\widetilde\Phi)(z)|\le2\varepsilon_*$. Thus
\[
 |\widetilde\Phi(z)|<\zeta/2,\quad
 \widetilde\Phi(\widehat z)>3b .
\]
Both bounds use only the individual block norms. In particular, $\varepsilon_*$ was chosen before $\widehat z$ was known.

With $z$ and $\widehat z$ now fixed, put $\beta_k=2^{-k}\lfloor2^k\widetilde\alpha\rfloor$ coordinatewise for $k\in\N$. Since $0\le\beta_k\le\widetilde\alpha\le \bar\alpha$ and $\widetilde\alpha\le2c$, we have $\beta_k\in \ratcoeffs_h$. For $\gamma\in E_i\subseteq E$, Lemma~\ref{l7.2} gives $b_{\gamma,k}\in \ratdual_\gamma$ supported on $I_i$ with $\|b_{\gamma,k}-f_\gamma\|<2^{-k}$. Put $\Phi_k=\sum_{\gamma\in E}\beta_k(\gamma)b_{\gamma,k}$. Since $\|f_\gamma\|\le1$,
\begin{align*}
 \|\widetilde\Phi-\Phi_k\|
 &\le\sum_{\gamma\in E}|\widetilde\alpha(\gamma)-\beta_k(\gamma)|\,\|f_\gamma\|
       +\sum_{\gamma\in E}\beta_k(\gamma)\|f_\gamma-b_{\gamma,k}\|\\
 &\le 2^{-k}\bigl(|E|+\|\widetilde\alpha\|_1\bigr).
\end{align*}
Choose $k$ so large that
\[
 2^{-k}\bigl(|E|+\|\widetilde\alpha\|_1\bigr)
 \bigl(1+\|z\|+\|\widehat z\|\bigr)<\min\{\zeta/2,b\}.
\]
Then $|\Phi_k(z)|<\zeta$ and $\Phi_k(\widehat z)>2b$. In particular $\Phi_k\ne0$. For each $\gamma\in\supp\beta_k$ choose $n_\gamma$ with $b_{\gamma,k}\in \ratdual_\gamma(n_\gamma)$. At stage $\max_{\gamma\in\supp\beta_k} n_\gamma$ these data define a group $G$ of label $h$ with $g_G=\Phi_k$ and $\supp G\subseteq J$. This proves~\eqref{8.9}.

Finally put $\alpha=\alpha_{G'}$ and choose $c'\in \coeffs_{h'}$ with $|\alpha|\le2c'$. Equations~\eqref{4.9}, \eqref{8.2}, \eqref{2.8} and~\eqref{4.2} give
\[
\begin{aligned}
 |g_{G'}(P_Iz)|
 &\le\sqrt2\,\langle|\alpha|,c\rangle
      +12\|\alpha\|_\infty\|\boldsymbol r\|_1+\|\boldsymbol\Delta\|_2\\
 &\le 2\sqrt2\cdot 2^{-\min(h,h')}+\frac38\,2^{-h'}+2^{-h}
 \le 5\cdot 2^{-\min(h,h')}.
\end{aligned}\qedhere
\]
\end{proof}

\section{Comparison of chains}
\label{s9}

\begin{lemma}\label{l9.1}
Let $\mathcal P\subseteq\N$ be the infinite set of original indices retained in Lemma~\ref{l7.1}, with $b$ and the intervals $I_i$ fixed. For every $N\in D$ and $m\in\N$ there are successive finite sets $A_1<\cdots<A_N$ in $\mathcal P\cap(m,\infty)$, a nonnegative $a\in c_{00}(\N)$ with $\supp a=\bigcup_{j=1}^N A_j$ and $\sum_{i\in A_j}a_i^2=1$ for each $j$, an admissible $N$-chain $(G_j)_{j=1}^N$ and integers $N=R_0<R_1<\cdots<R_N$ as follows. Put
\[
z_j=\sum_{i\in A_j}a_ix_i,\quad \widehat z_j=\sum_{i\in A_j}a_iy_i,\quad g_j=g_{G_j},\quad h_j=h_{G_j}.
\]
The interval hulls $J_j$ of $\bigcup_{i\in A_j}I_i$ satisfy
\begin{equation}
\label{9.1}
\supp G_j\subseteq J_j,\quad \min J_j\ge R_{j-1},\quad \|z_j\|\le 9,\quad |g_j(z_j)|<1/N,\quad g_j(\widehat z_j)>2b,
\end{equation}
\begin{equation}
\label{9.2}
\Bigl(\sum_{d\in D,\ d>R_j}\semid_d(z_j)^2\Bigr)^{1/2}<1/N.
\end{equation}
For every admissible group $G$ with label $h'\ne h_j$ and every interval $I$,
\begin{equation}
\label{9.3}
|g_G(P_Iz_j)|\le 5\cdot 2^{-\min(h',h_j)}.
\end{equation}
\end{lemma}

\begin{proof}
Choose $h_1\in H_N$ and put $m_0'=m$. Once $h_j$ and $R_{j-1}$ are fixed, use the tail
\[
 \mathcal P_j=\{i\in\mathcal P:i>m_{j-1}',\ \min I_i\ge R_{j-1}\}.
\]
This set is infinite since the original intervals are successive. Apply Proposition~\ref{p8.2} there with $(h,\zeta,\varepsilon)=(h_j,1/N,1/N)$. Let $A_j$ be the coefficient support, set $m_j'=\max A_j$ and keep the coefficients on $A_j$. This gives \eqref{9.1} and \eqref{9.3}. Choose $R_j>R_{j-1}$ by \eqref{4.6} to obtain \eqref{9.2}. For $j<N$ set $h_{j+1}=\sigma(N,G_1,\dots,G_j)$.

Set $a_i=0$ off $\bigcup_j A_j$. The $J_j$ are successive, so $G_1<\cdots<G_N$. If $G_j$ is available at stage $n_j$, all groups are available at $\max_j n_j$, as required in \eqref{4.4}.
\end{proof}

\begin{lemma}\label{l9.2}
For the data of Lemma~\ref{l9.1} one has
\[
\Bigl\|\sum_{j=1}^N z_j\Bigr\|\le 80\sqrt N .
\]
\end{lemma}

\begin{proof}
Write $\boldsymbol z=\sum_{j=1}^N z_j$. Since $g_j\ne 0$, \eqref{4.3} and \eqref{9.1} give
\begin{equation}
\label{9.4}
h_j\ge N\ (1\le j\le N),\quad h_j>\max\supp G_{j-1}\ge R_{j-2}\quad(2\le j\le N).
\end{equation}
For each $d\in D$ partition $\{1,\dots,N\}$ into $\mathcal I_-(d),\mathcal I_0(d),\mathcal I_+(d)$. If $d\le N$, put all indices in $\mathcal I_+(d)$; if $d>R_N$, put all in $\mathcal I_-(d)$. Otherwise take the unique $s$ with $R_{s-1}<d\le R_s$ and put
\[
\mathcal I_-(d)=[1,s),\quad
 \mathcal I_0(d)=\{s,s+1\}\cap[1,N],\quad
 \mathcal I_+(d)=[s+2,N].
\]
Intervals here are sets of integer indices and are empty if the lower endpoint exceeds the upper one. It follows from \eqref{9.4} that $h_j\ge\max(d,N)$ for every $j\in \mathcal I_+(d)$; for $j\in \mathcal I_-(d)$ one has $d>R_j$. For $F\subseteq\{1,\ldots,N\}$ write $\boldsymbol z_F=\sum_{j\in F}z_j$ with $\boldsymbol z_\emptyset=0$. By \eqref{9.2} and Minkowski's inequality,
\begin{equation}
\label{9.5}
\Bigl(\sum_{d\in D}\semid_d(\boldsymbol z_{\mathcal I_-(d)})^2\Bigr)^{1/2}\le\sum_{j=1}^N\Bigl(\sum_{d\in D,\ d>R_j}\semid_d(z_j)^2\Bigr)^{1/2}\le 1 .
\end{equation}
Since $|\mathcal I_0(d)|\le 2$,
\begin{equation}
\label{9.6}
\sum_{d\in D}\semid_d(\boldsymbol z_{\mathcal I_0(d)})^2\le 2\sum_{j=1}^N\sum_{d\in D}\semid_d(z_j)^2\le 162N .
\end{equation}
Fix $d$ with $\mathcal I_+(d)\ne\emptyset$ and put $\boldsymbol z'=\boldsymbol z_{\mathcal I_+(d)}$. This is a final interval projection of $\boldsymbol z$, hence $\|\boldsymbol z'\|\le\|\boldsymbol z\|$. Test it on any admissible $d$-chain $(G_t')$ restricted to an interval $I$, writing $g_t'=g_{G_t'}$, $h'_t=h_{G_t'}$. If all groups miss $\supp(P_I\boldsymbol z')$ the test is zero. Otherwise let $t_0$ be the first index with $\supp G_{t_0}^\prime\cap\supp(P_I\boldsymbol z^\prime)\ne\emptyset$. By \eqref{4.9} the contribution of $G_{t_0}^\prime$ is at most $r_d\|\boldsymbol z\|$. For $t>t_0$, \eqref{4.3} and $\min J_j\ge N$ imply $h'_t>\max\supp G_{t_0}'\ge N$ and $h'_t\ge d$.

Expand the remaining terms over $t>t_0$, $j\in \mathcal I_+(d)$. For $h'_t\ne h_j$ there are at most $Nd$ terms; apply \eqref{9.3} to get
\begin{equation}
\label{9.7}
r_d\sum_{t>t_0}\sum_{\substack{j\in \mathcal I_+(d)\\ h_j\ne h'_t}}|g_t'(P_Iz_j)|\le 5N\,d^{3/4}2^{-\max(d,N)}=:\mathrm{err}_{d,N} .
\end{equation}
For the equal labels put
\[
 \mathcal M_d=\{(t,j):t_0<t\le d,\ j\in \mathcal I_+(d),\ h'_t=h_j\}.
\]
If $\mathcal M_d\ne\emptyset$, Lemma~\ref{l4.3} gives $d=N$. The labels increase strictly on each chain, so there is a unique pair with largest common label in $\mathcal M_d$. Its contribution before multiplication by $r_N$ is at most $9$ by~\eqref{4.9}. This label determines all the preceding groups on both chains. Hence $g_t'=g_j$ for every other pair in $\mathcal M_d$, and for such a pair
\[
 |g_t'(P_Iz_j)|\le
 \begin{cases}
  1/N,&J_j\subseteq I,\\
  0,&J_j\cap I=\emptyset,\\
  9,&\text{otherwise}.
 \end{cases}
\]
The first case uses~\eqref{9.1}. Since the $J_j$ are successive, at most two meet $I$ without lying in it. Each $j$ occurs in at most one pair. With $\mathbf 1_{\{N\}}$ denoting the indicator of $\{N\}$, we obtain
\[
 r_d\sum_{(t,j)\in\mathcal M_d}|g_t'(P_Iz_j)|
 \le r_N\bigl(9+N/N+2\cdot9\bigr)\mathbf 1_{\{N\}}(d)
 =28r_N\mathbf 1_{\{N\}}(d).
\]

Taking the supremum over all tests at each $d$ gives
\begin{equation}
\label{9.8}
\semid_d(\boldsymbol z_{\mathcal I_+(d)})\le r_d\|\boldsymbol z\|+\mathrm{err}_{d,N}+28r_N\mathbf 1_{\{N\}}(d),
\end{equation}
which also holds for $\mathcal I_+(d)=\emptyset$. Since $2\max(d,N)\ge d+N$ and $\sum_{d\ge 1}d^22^{-d}=6$,
\[
\sum_{d\in D}\mathrm{err}_{d,N}^2\le 25N^2\,2^{-N}\sum_{d=1}^\infty d^22^{-d}=150N^2\,2^{-N}\le 600 .
\]
The supports of the $z_j$ are successive. Hence
\[
 \|\boldsymbol z\|_2^2=\sum_{j=1}^N\|z_j\|_2^2\le81N .
\]
For each $d$ use subadditivity on the three pieces $\mathcal I_-(d),\mathcal I_0(d),\mathcal I_+(d)$. Minkowski's inequality in $\ell_2(D)$, together with~\eqref{9.5}, \eqref{9.6} and~\eqref{9.8}, gives
\[
 \Bigl(\sum_{d\in D} \semid_d(\boldsymbol z)^2\Bigr)^{1/2}
 \le 1+\sqrt{162N}+\|\boldsymbol r\|_2\,\|\boldsymbol z\|+10\sqrt6+28r_N .
\]
By~\eqref{4.6} and $\|\boldsymbol r\|_2\le\|\boldsymbol r\|_1=1/32$,
$$
 \|\boldsymbol z\|
 \le 9\sqrt N+1+\sqrt{162N}+\tfrac1{32}\|\boldsymbol z\|+10\sqrt6+28r_N,
 $$
 and hence
 $$
 \frac{31}{32}\|\boldsymbol z\|
 \le(9+\sqrt{162})\sqrt N+1+10\sqrt6+28r_N .
$$
Since $\sqrt N\ge 2^{12}$ and $r_N\le1$, this gives
\[
 \frac{\|\boldsymbol z\|}{\sqrt N}
 <\frac{32}{31}\left(22+\frac{54}{4096}\right)<23<80.\qedhere
\]
\end{proof}

\begin{proof}[Proof of Theorem~\ref{thm:block}]
Fix $\mathcal P$ and $b$ by Lemma~\ref{l7.1} before choosing $m$ or $N$. For each $N,m$ use Lemma~\ref{l9.1} on this same $\mathcal P$. The sets $A_j$ are disjoint, so $\sum_i a_i^2=N$ and $\|a\|_\infty\le 1$; the first bound in \eqref{1.3} follows from Lemma~\ref{l9.2}. For $\widehat{\boldsymbol z}=\sum_j \widehat z_j$ the functional $r_N\sum_j g_j$ belongs to $\tests_N$ by \eqref{4.4}, and the original intervals $J_j$ are successive. Hence
\[
\|\widehat{\boldsymbol z}\|\ge \semid_N(\widehat{\boldsymbol z})\ge r_N\sum_{j=1}^N g_j(\widehat z_j)\ge 2bN^{3/4}. \qedhere
\]
\end{proof}

\section{Compact perturbations of the inclusion}
\label{s10}

\begin{lemma}\label{l10.1}
Let $\frY$ be a closed subspace of $\frX$ and $T\in \ops(\frY,\frX)$. For every normalized weakly null sequence $(u_i)$ in $\frY$,
\begin{equation}
\label{10.1}
\dist(Tu_i,\R u_i)\to 0 .
\end{equation}
\end{lemma}

\begin{proof}
Otherwise take a subsequence on which the distances are at least $2\eta>0$. Put $B=1+\|T\|$. Choose $\varepsilon_i>0$ with $\sum_i\varepsilon_i<1/2$ and $(1+4B)\varepsilon_i<\eta$ for all $i$. Starting with $m^{\frX}_0=0$, pass to a subsequence and take $m^{\frX}_i>m^{\frX}_{i-1}$ such that, with $I_i=(m^{\frX}_{i-1},m^{\frX}_i]$,
\[
\|u_i-P_{I_i}u_i\|<\varepsilon_i,\quad \|Tu_i-P_{I_i}Tu_i\|<\varepsilon_i .
\]
Indeed, weak nullity of both sequences gives head norms less than $\varepsilon_i/2$ on $[1,m^{\frX}_{i-1}]$ at a sufficiently late index, and at that index we choose $m^{\frX}_i$ so that both remaining tails have norm less than $\varepsilon_i/2$. Put
\[
x_i=\frac{P_{I_i}u_i}{\|P_{I_i}u_i\|},\quad y_i=P_{I_i}Tu_i .
\]
Then $\|x_i-u_i\|<2\varepsilon_i$ and $\|y_i\|\le B$. For $|t|\le 2B$,
\[
\|y_i-tx_i\|\ge\|Tu_i-tu_i\|-\varepsilon_i-2|t|\varepsilon_i\ge\eta,
\]
while for $|t|>2B$ we have $\|y_i-tx_i\|\ge |t|-B>B\ge\eta$.

Apply Theorem~\ref{thm:block} to these pairs. For every $N\in D$ the resulting $u_a=\sum_i a_iu_i$ belongs to $\frY$ and satisfies
$$
 \|u_a\|  \le \Bigl\|\sum_i a_ix_i\Bigr\|+2\sum_i a_i\varepsilon_i
           \le 80\sqrt N+1,
 $$
 and
 $$
 \|Tu_a\| \ge \Bigl\|\sum_i a_iy_i\Bigr\|-\sum_i a_i\varepsilon_i
           \ge 2bN^{3/4}-1.
$$
Here $\|a\|_\infty\le 1$, and only the untruncated vectors $u_i$ are used as arguments of $T$. Thus $2bN^{3/4}-1\le\|T\|(80\sqrt N+1)$ for arbitrarily large $N$ with the same $b>0$, a contradiction.
\end{proof}

\begin{lemma}\label{l10.2}
If $\frY\subseteq \frX$ is closed and infinite dimensional and $T\in \ops(\frY,\frX)$, there is a scalar $\lambda\in\R$ such that for every bounded weakly null sequence $\{u_i\}$ in $\frY$,
\begin{equation}
\label{10.2}
\|Tu_i-\lambda u_i\|\to 0.
\end{equation}
\end{lemma}

\begin{proof}
For each $i$ the subspace $\frY\cap\ker P_{[1,i]}$ has finite codimension in $\frY$, so it contains a unit vector $u_i^0$. By Corollary~\ref{c6.3}, $|f(u_i^0)|\le\|f-P_{[1,i]}^*f\|\to 0$ for $f\in \frX^*$, and Hahn--Banach gives $u_i^0\rightharpoonup 0$ in $\frY$. For any normalized weakly null sequence $(u_i)$ in $\frY$ choose $\lambda_i$ minimizing $\|Tu_i-\lambda_iu_i\|$ on $[-2\|T\|,2\|T\|]$; this is the unrestricted minimum by the reverse triangle inequality. By Lemma~\ref{l10.1}, $\|Tu_i-\lambda_iu_i\|\to 0$.

Suppose two subsequential limits $\lambda,\lambda'$ arise, possibly from different sequences. There are normalized weakly null sequences $(u_i),(v_i)$ with $Tu_i-\lambda u_i\to 0$ and $Tv_i-\lambda' v_i\to 0$ in norm. By alternating the head and tail selection of Lemma~\ref{l10.1} for the two sequences, pass to subsequences with intervals $I^u_1<I^v_1<I^u_2<I^v_2<\cdots$ such that
\[
\|u_i-P_{I^u_i}u_i\|+\|v_i-P_{I^v_i}v_i\|\to 0 .
\]
Then $1-o(1)\le\|P_{I_i^u}(u_i+v_i)\|\le\|u_i+v_i\|\le2$. On a tail the normalized sums are weakly null. Lemma~\ref{l10.1} and the same minimizing choice give bounded scalars $\lambda_i^\Sigma$ with
\[
w_i^\Sigma:=(\lambda-\lambda_i^\Sigma)u_i+(\lambda'-\lambda_i^\Sigma)v_i\longrightarrow0 .
\]
Since $I^u_i\cap I^v_i=\emptyset$,
\[
 |\lambda-\lambda_i^\Sigma|\|P_{I^u_i}u_i\|
 \le\|w_i^\Sigma\|+|\lambda'-\lambda_i^\Sigma|\|v_i-P_{I^v_i}v_i\|\longrightarrow0.
\]
As $\|P_{I^u_i}u_i\|\to1$, this gives $\lambda_i^\Sigma\to\lambda$. Interchanging the two sequences gives $\lambda_i^\Sigma\to\lambda'$, hence $\lambda=\lambda'$.

The bounded minimizing scalars therefore have the same limit for all normalized weakly null sequences. If a bounded weakly null sequence violates \eqref{10.2}, pass to a subsequence on which the left norm stays above a positive constant; the norms of $u_i$ then stay away from zero, and normalizing gives a contradiction.
\end{proof}

\begin{proof}[Proof of Theorem~\ref{thm:main}]
By \eqref{4.7}, Proposition~\ref{p4.5} and Corollary~\ref{c6.3}, $\frX$ is infinite dimensional and reflexive with a bimonotone basis. Let $\frY$ and $T$ be as in Lemma~\ref{l10.2} and put $K_T=T-\lambda\,\iota_{\frY,\frX}$.

As $\frX$ is reflexive with separable dual, bounded closed balls in $\frY$ are weakly compact and metrizable. Every bounded sequence $(y_i^\prime)$ in $\frY$ thus has a weakly convergent subsequence. By \eqref{10.2},
\[
 y_{i_j}^\prime\rightharpoonup y\ \text{in }\frY
 \quad\Longrightarrow\quad
 \|K_Ty_{i_j}^\prime-K_Ty\|
 =\|T(y_{i_j}^\prime-y)-\lambda(y_{i_j}^\prime-y)\|\longrightarrow0 .
\]
Thus $K_T$ is compact. For every $K\in\cpt(\frY,\frX)$ and the unit vectors $u_i^0\rightharpoonup0$ from Lemma~\ref{l10.2}, we have $Ku_i^0\to0$. Hence
\[
\|T-K\|\ge\lim_i\|(T-K)u_i^0\|=|\lambda|,\quad \|T-K_T\|=|\lambda|.
\]
Taking the infimum over $K$ yields $\dist(T,\cpt(\frY,\frX))=|\lambda|$. In particular the scalar is unique and the sum in \eqref{1.1} is a topological direct sum.

For $\frY=\frX$ there is also convergence in operator norm,
\begin{equation}
\label{10.3}
\|K_T-K_TP_{[1,n]}\|\to 0 .
\end{equation}
Otherwise, for some $\delta_T>0$ there are $n_j\uparrow\infty$ and $v'_j\in B_{\frX}$ with $u'_j=P_{(n_j,\infty)}v'_j$ and $\|K_Tu'_j\|\ge\delta_T$ for all $j$. Yet $\|u'_j\|\le1$ and
\[
 |f(u'_j)|\le\|f-P_{[1,n_j]}^*f\|\longrightarrow0\quad(f\in\frX^*)
\]
by shrinking. Now \eqref{10.2} gives $\|K_Tu'_j\|\to0$, a contradiction. Each $K_TP_{[1,n]}$ has finite rank.

Finally define $\frX_\C=\frX+\mathrm i \frX$ with
\[
\|x+\mathrm i y\|_{\C}=\sup_{t\in\R}\|x\cos t-y\sin t\| .
\]
Multiplication by $e^{\mathrm i s}$ translates the parameter $t$, and $\max(\|x\|,\|y\|)\le\|x+\mathrm i y\|_{\C}\le\|x\|+\|y\|$. Thus the realification is isomorphic to $\frX\oplus \frX$ and is reflexive; its weak topology coincides with the complex weak topology, since each continuous real functional $f$ is the real part of $z\mapsto f(z)-\mathrm i f(\mathrm i z)$. Weak compactness of the unit ball gives reflexivity over $\C$. For a bounded complex-linear $T$ on $\frX_\C$, write $Tx=T_{\rm R}x+\mathrm i T_{\rm I}x$ for $x\in \frX$. Both real components are bounded. By the real case,
\[
 T_{\mathrm R}=\lambda_{\mathrm R} I_{\frX}+K_{\mathrm R},
 \quad T_{\mathrm I}=\lambda_{\mathrm I} I_{\frX}+K_{\mathrm I},
 \quad K_{\mathrm R},K_{\mathrm I}\in\cpt(\frX).
\]
Writing $K^{\C}(x+\mathrm i y)=Kx+\mathrm i Ky$, complex linearity gives
\[
T=(\lambda_{\rm R}+\mathrm i\lambda_{\rm I})I_{\frX_\C}+K_{\rm R}^{\C}+\mathrm i K_{\rm I}^{\C} .
\]
Each complexified compact operator is compact by successive subsequence selection in the two real coordinates, and uniqueness follows from noncompactness of $I_{\frX_\C}$.
\end{proof}
\hskip2mm
\noindent\textbf{Declaration of AI Assistance.}
The authors used ChatGPT (OpenAI) to discuss and develop mathematical arguments and improve the writing. We carefully reviewed every suggestion given by AI and independently checked the mathematical content. Authors take full responsibility for the final manuscript.

\hskip3mm

\end{document}